\documentclass[a4paper,11pt]{article}
\usepackage[margin=1in]{geometry}
\usepackage{tikz}
\usepackage[small,bf,hang]{caption}
\usepackage{float}
\usepackage{algorithm}
\usepackage{algpseudocode}

\usepackage{amsmath,enumitem}
\usepackage{amsfonts}
\usepackage{amssymb}
\usepackage{amsthm}
\usepackage{graphicx}
\usepackage{subfig}
\usepackage{tikz}
\usetikzlibrary{backgrounds}

\usepackage{amsmath,amsthm,amssymb}
\usepackage{tikz}
\usepackage{hyperref}
\hypersetup{colorlinks=true,    citecolor = blue,    linkcolor=black,    filecolor=magenta,    urlcolor=cyan}

\tikzstyle{vertex} = [fill=black, circle, inner sep = 0pt, minimum size = 1.5mm]
\tikzstyle{edge} = [->, >=latex]
\tikzstyle{arc} = [->, >=latex, bend angle=45, bend right]

\newtheorem{theorem}{Theorem}

\newtheorem{corollary}{Corollary}
\newtheorem{proposition}{Proposition}
\newtheorem{lemma}{Lemma}

\newcommand{\rar}{\rightarrow}
\title{TS-reconfiguration in Tournaments}

\title{Reconfiguration of acyclic sets in tournaments}

\author{Manoj Belavadi
 \thanks{Computer Science Unit, Indian Statistical Institute, Chennai Centre, Chennai 600029, India. Email: \texttt{mbelavadi@isichennai.res.in}. ORCID: 0000-0002-3153-2339. Research supported by Anusandhan National Research Foundation (ANRF), Govt. of India, under the National Postdoctoral Fellowship (NPDF) program (No. PDF/2025/005208).}
 \and Kathie Cameron
 \thanks{Department of Mathematics, Wilfrid Laurier University,
 Waterloo, ON, Canada, N2L 3C5. Email: \texttt{kcameron@wlu.ca}. ORCID: 0000-0002-0112-2494. 
 We acknowledge the support of the Natural Sciences and Engineering Research Council of Canada (NSERC), [funding reference numbers RGPIN-2016-06517 and RGPIN-2025-05846]. 
Cette recherche a \'et\'e financ\'ee par le Conseil de recherches en sciences naturelles et en g\'enie du Canada (CRSNG), [num\'eros de r\'ef\'erence RGPIN-2016-06517 and RGPIN-2025-05846].}
 \and Ni Luh Dewi Sintiari
 \thanks{Department of Informatics, Universitas Pendidikan Ganesha,
 Bali, Indonesia, 81116. Email: \texttt{nld.sintiari@gmail.com}. ORCID: 0000-0002-6562-4434. Research supported by the Natural Sciences and Engineering Research Council of Canada (NSERC) grant RGPIN-2016-06517.}
 \and Sophie Spirkl
 \thanks{Department of Combinatorics and Optimization,
University of Waterloo, ON, Canada, N2L 3E9. Email: \texttt{sophie.spirkl@uwaterloo.ca}.  We acknowledge the support of the Natural Sciences and Engineering Research Council of Canada (NSERC), [funding reference number RGPIN-2020-03912].
Cette recherche a \'et\'e financ\'ee par le Conseil de recherches en sciences naturelles et en g\'enie du Canada (CRSNG), [num\'ero de r\'ef\'erence RGPIN-2020-03912]. This project was funded in part by the Government of Ontario.  This research was conducted while Spirkl was an Alfred P. Sloan Fellow. This research was undertaken, in part, thanks to funding from the Canada Research Chairs Program.}}

\begin{document}
\maketitle

\begin{abstract}
    A \emph{tournament} $T$ = ($V$, $E$) is a simple directed graph such that for any two vertices $u,\ v \in V(T)$, there is exactly one edge between $u$ and $v$. We use $u\rar v$ to denote an edge directed from $u$ to $v$. A \emph{transitive} tournament is a tournament whose vertices can be ordered ($v_1$, $v_2$,\dots,$v_n$) such that $v_i\rar v_j$ if $i< j$. We define an acyclic set in a tournament as a set of vertices which induces a transitive subtournament. In this paper we study reconfiguration of acyclic sets in tournaments. We prove that deciding whether we can transform one acyclic set of a tournament to another acyclic set under token addition and removal is PSPACE-complete. For some classes of tournaments, we also study the reconfiguration of acyclic sets under the token sliding model.
\end{abstract}

\emph{ Some of the results in this paper appeared in the first author's PhD thesis \cite{thesis}. }

\section{Introduction}

 Consider the solution space of a source problem of a graph, such as the set of all dominating sets, the set of all independent  sets, or the set of all vertex covers of the given graph. Reconfiguration problems arise when we want to find a step-by-step transformation (known as a \emph{reconfiguration sequence}) from one feasible solution to another. If the solution to a source problem is a subset of vertices, we can view it as a set of tokens where tokens are placed on the vertices corresponding to a feasible solution. For problems of this type, three kinds of reconfiguration steps have been defined in the literature.
 \begin{itemize}
     \item Token Addition and Removal (TAR): We can add or remove a token as long as the number of tokens does not cross a set threshold.
     \item Token Jumping (TJ): We can move a token from one vertex to another.
     \item Token sliding (TS): We can slide a token from a vertex $u$ to a vertex $v$ if there is an edge from $u$ to $v$.
 \end{itemize}
Note that the number of tokens remains constant under TJ and TS reconfiguration steps. Also, if the given graph is directed, then we can slide a token from $u$ to $v$ only if there is a directed edge from $u$ to $v$. Here, we mainly concentrate on the token sliding model, which was first introduced by Hearn and Demaine \cite{demaine2005}. For reconfiguration problems where a bound or threshold is defined on the size of intermediate solutions, Ito et al. \cite{Ito}, defined the token addition and removal model. The token jumping model was defined in \cite{kaminski2012} by Kami\'nski, Medvedev, and Milani\u c, and they proved that, given any two independent sets $A$ and $B$ of size $k$ in an undirected graph $G$, there is a sequence of TAR steps (keeping the size of the set between $k$ and $k-1$) between $A$ and $B$ if and only if there is a sequence of TJ steps between $A$ and $B$.

A \emph{reconfiguration graph} of independent sets is a graph whose vertices represent independent sets and the adjacency relation between two independent sets is defined under one of the three reconfiguration steps listed above. Reconfiguration graphs of vertex covers and feedback vertex sets are defined similarly. A path from $A$ to $B$ in the reconfiguration graph corresponds to a reconfiguration sequence from $A$ to $B$. Over the last decade, the reconfiguration of independent sets in undirected graphs have been widely studied.

\begin{theorem}[\cite{demaine2005}]\label{TSundirected}
    Given two independent sets $A$ and $B$ of size $k$ in an undirected graph $G$, deciding whether there is a path from $A$ to $B$ under TS is PSPACE-complete.
\end{theorem}

The problem, under TS, remains PSPACE-complete for more restricted graph classes such as planar graphs \cite{demaine2005}. Subsequent research has been focused on finding restricted graph classes for which the problem can be solved in polynomial time. In \cite{demaine2014}, it was proved that the problem can be solved in polynomial time for trees and they asked whether the problem can be solved in polynomial time for interval graphs. Yamada and Uehara \cite{TS-interval} proved that the problem can be solved in polynomial time for proper interval graphs which was later extended to interval graphs by Bonamy and Bousquet \cite{TS-chordal}. They also studied chordal graphs and proved that the problem is PSPACE-complete on split graphs, which is a subclass of chordal graphs. However, the reconfiguration of independent sets in directed graphs has received  less attention.

In \cite{TS-directed}, Ito et al. studied the reconfiguration of independent sets in directed graphs where one can slide a token from $u$ to $v$ only if there is an edge directed from $u$ to $v$. Note that since an undirected edge can be represented by two directed edges with the same endpoints in opposite directions, the directed version of the token sliding model is a generalization of the undirected version.

\begin{theorem}[\cite{TS-directed}]
    Given any two independent sets $A$ and $B$ of a digraph, deciding whether there is a path from $A$ to $B$ under TS is PSPACE-complete. \label{thm:thm2}
\end{theorem}

An \emph{oriented graph} is a digraph such that there is at most one directed edge between any pair of vertices and a \emph{polytree} is a digraph whose underlying undirected graph is a tree. In \cite{TS-directed}, it was also proved that the problem is NP-complete in oriented graphs but polynomial time solvable in polytrees. In \cite{Banerjee2024}, it was proved that the problem remains PSPACE-complete for oriented split graphs, bipartite graphs and bounded treewidth graphs. The parametrized complexity of reconfiguration of acyclic sets, under TS, in digraphs has been studied recently, see \cite{Houdaigoui2026}; in particular, \cite{Houdaigoui2026} proves:

\begin{theorem}[\cite{Houdaigoui2026}]
Acyclic set reconfiguration under TS is PSPACE-complete in semi-complete digraphs, but is FPT with respect to each of the following parameters: 
\begin{itemize}
    \item size of the acyclic set; 
    \item directed pathwidth/treewidth; 
    \item maximum number of times a token visits a vertex in a reconfiguration sequence. 
\end{itemize}
\end{theorem}

A \emph{tournament} $T$ = ($V$, $E$) is a simple directed graph such that for any two vertices $u,\ v \in V(T)$, there is exactly one edge between $u$ and $v$. We use $u\rar v$ to denote an edge directed from $u$ to $v$. A \emph{transitive} tournament is a tournament whose vertices can be ordered ($v_1$, $v_2$,\dots,$v_n$) such that $v_i\rar v_j$ if $i< j$. We call this unique ordering $(v_1$, $v_2$,\dots,$v_n)$ the \emph{standard ordering} of vertices of a transitive tournament.  An \emph{acyclic set} in a tournament is a subset of vertices which induces a transitive tournament. A \emph{$k$-acyclic set} is an acyclic set containing $k$ vertices. In this paper we focus on reconfiguration of acyclic sets in tournaments. To our knowledge, no one has studied reconfiguration of acyclic sets in tournaments. The rest of the paper has been structured as follows, in Section \ref{sec:term} we define most of the terminologies used in this paper, in Section \ref{sec:comp} we prove that, for a tournament, deciding whether there exists a TAR reconfiguration sequence between two acyclic sets of size at least $\ell$ such that at each step we have at least $\ell$ tokens is PSPACE-complete. In Sections \ref{sec:d4} and \ref{sec:u5}, we study the reconfiguration of acyclic sets under token sliding in $D_4$-free tournaments and $U_5$-free tournaments, respectively. Both classes of tournaments are highly structured \cite{Liu, Gliu}, yet have unbounded directed pathwidth, thus making them ideal candidates to better understand TS in tournaments. 

\section{Terminology}\label{sec:term}

A \emph{directed graph} is a triple consisting of a vertex-set $V(G)$, an edge-set $E(G)$, and a function assigning each edge an ordered pair of vertices. The first vertex of the ordered pair is the \emph{tail} of the edge and the second is the \emph{head}; together, they are the \emph{endpoints}. We say an edge in a directed graph is \emph{directed} from its tail to its head. A \emph{directed loop} is a directed edge whose endpoints are the same. \emph{Multiple directed edges} are directed edges with same tail and same head. We use \emph{digraph} to mean a directed graph with no directed loops or multiple directed edges. In a digraph, there can be at most one edge from a vertex $u$ to $v$. The edge-set of a digraph can be represented by a set of ordered pairs $e$ = ($u$,$v$) of vertices where $u$ is the tail of $e$ and $v$ is the head of $e$. We use $u \rar v$ to denote an edge directed from $u$ to $v$.

A \emph{directed path} on $n$ vertices is a digraph with vertex-set $\{v_1,v_2,\dots,v_n\}$ and edges $v_i \rar v_{i+1}$ for all $i\in \{1,2,\dots,n-1\}$. We sometimes say it is a path from $v_1$ to $v_n$. A \emph{directed cycle} on $n$ vertices is a digraph with vertex-set $\{v_1,v_2,\dots,v_n\}$ and edges $v_i \rar v_{i+1}$ for all $i$ (mod $n$). The \emph{length} of a directed path (cycle) is the number of directed edges in it. An \emph{independent set} in a digraph is a set of vertices no two of which have an edge between them.

For a digraph $G$, a digraph $H$ is said to be a \emph{subgraph} of $G$ if $V(H)\subseteq V(G)$ and $E(H)\subseteq E(G)$. For a vertex $v$ of a digraph $G$, the graph $G$-$v$ is obtained from $G$ by deleting the vertex $v$ and deleting the edges of $G$ which have $v$ as one of their endpoints. For $X\subseteq V(G)$, we use $G$-$X$ to denote the graph obtained from $G$ by deleting each vertex in $X$. For a subset $M\subseteq E(G)$, we use $G$-$M$ to denote the graph obtained by deleting $M$ from $G$, that is, the graph with vertex-set $V(G)$ and edge-set $E(G)\setminus M$. A subgraph $H$ of a digraph $G$ is said to be \emph{induced} if $H$ can be obtained from $G$ by deleting the vertices not in $H$. Two digraphs $G$ and $H$ are \emph{isomorphic} if there is a bijection $f: \ V(G) \rightarrow V(H)$ such that $u\rar v$ in $E(G)$ if and only if $f(u)\rar f(v)$ in $E(H)$. When $H$ is isomorphic to an induced subgraph of $G$, we say $G$ \emph{contains} $H$ or \emph{$H$ is in $G$}. For $S\subseteq V(G)$, we use $G[S]$ to denote the induced subgraph of $G$ obtained by deleting every vertex not in $S$, and say that $G[S]$ is the subgraph of $G$ induced by $S$. 

For a (di)graph $H$, we say a (di)graph $G$ is \emph{$H$-free} if there is no induced subgraph of $G$ isomorphic to $H$. For a digraph $H$, the \emph{underlying undirected graph} is an undirected graph obtained from $H$ by ignoring the direction on all edges. A digraph $H$ is \emph{connected} if the underlying undirected graph of $H$ is connected; otherwise $H$ is \emph{disconnected}. A digraph $H$ is \emph{strongly connected} if, for any pair of vertices $u$ and $v$ of $H$, there is a directed path from $u$ to $v$ and a directed path from $v$ to $u$. A \emph{strongly connected component} of a digraph is a maximal strongly connected subgraph.

\section{Complexity}\label{sec:comp}

We first prove a property about directed cycles in tournaments which was proved in \cite{Vishnoi}. We give proof here for completeness.

\begin{lemma}[\cite{Vishnoi}]\label{cycle}
    Every tournament with a directed cycle has a directed cycle of length 3.
\end{lemma}
\begin{proof}
    Let $T$ be a tournament. The proof is by induction on the length of the shortest directed cycle. Let $D$ be a directed cycle in $T$. If $D$ is of length 3, then the result holds. If $D$ is of length more than 3, then choose three consecutive vertices on the cycle, say $a\rar b \rar c$. Consider the edge between the vertices $a$ and $c$. If $c\rightarrow a$, then we have a directed cycle of length 3, $a\rar b \rar c\rar a$. If not, then $a\rightarrow c$ and we have a shorter directed cycle, $D\setminus\{b\}$, in $T$. Thus the result follows by induction.
\end{proof}

Given an undirected graph $G$, a \emph{vertex cover} of $G$ is a subset $W\subseteq V(G)$ such that removing every vertex in $W$ results in an edgeless graph. It is well known that, given an arbitrary undirected graph $G$, deciding whether there exists a vertex cover of size at most $\ell$ is NP-complete.
\begin{theorem}[\cite{Ito}]\label{vertexcover}
    Given any two vertex covers $A$ and $B$ of a graph $G$ of size at most $\ell$, deciding whether there exists a TAR reconfiguration sequence between $A$ and $B$ such that at each step we have at most $\ell$ tokens is PSPACE-complete.
\end{theorem}

Given a tournament $T$, a \emph{feedback vertex set} of $T$ is a subset $W'\subseteq V(T)$ such that removing every vertex in $W'$ results in an acyclic digraph. In \cite{Vishnoi}, it was proved that deciding whether an arbitrary tournament has a feedback vertex set of size at most $k$ was NP-complete. We use a similar reduction to prove the following result.

\begin{theorem}\label{FBVS}
    Deciding whether there exists a TAR reconfiguration sequence between two feedback vertex sets of size at most $\ell$ in a tournament such that at each step we have at most $\ell$ tokens is PSPACE-complete.
\end{theorem}
\begin{proof}
   Let $G$ = ($V$, $E$) be an undirected graph and let $A$ and $B$ be two vertex covers of $G$ of size at most $\ell$. We construct a tournament $T$ and we prove that there are two feedback vertex sets $A^{'}$ and $B^{'}$ in $T$ of size at most $\ell$ such that there is a TAR reconfiguration sequence between feedback vertex sets $A^{'}$ and $B^{'}$ if and only if there is a TAR reconfiguration sequence between vertex covers $A$ and $B$. Let $V(G)$ = $\{v_1,v_2,\dots,v_n\}$. Define $T$ = ($V^{'}$, $E^{'}$) as follows:
        \begin{align*}
           & V^{'} = \{v_{11}, v_{12}, v_{21}, v_{22}, \dots, v_{n1}, v_{n2}\} \\
           & E_1 = \cup_{i = 1}^{n} \{(v_{i1}, v_{i2})\} \\
           & E_2 = \cup_{v_iv_j\in E, \ i<j} \{\{(v_{j1}, v_{i1})\} \cup \{(v_{ik}, v_{jl})\mid \text{for all } k,l\in \{1,2\} \text{ such that } (k,l)\neq (1,1)\}\} \\
           & E_3 = \cup_{v_iv_j\notin E, \ i<j} \{(v_{ik}, v_{jl}) \mid \text{for all } k,l\in \{1,2\}\} \\
           & E^{'} = E_1 \cup E_2 \cup E_3
    \end{align*}

    We can clearly see that every edge $v_iv_j$, $i < j$, in $G$ corresponds to a directed cycle $v_{i1}\rar v_{i2}\rar v_{j1}\rar v_{i1}$ in $T$. Note that there are only three types of directed cycles of length 3 in $T$. The first type is $v_{i1}\rar v_{i2}\rar v_{j1}\rar v_{i1}$, for some $i < j$, which implies there is an edge $v_iv_j$ in $G$. The second type is $v_{i1}\rar v_{kl}\rar v_{j1}\rar v_{i1}$, for some $i < k < j$ and $l\in (1,2)$, which also implies there is an edge $v_iv_j$ in $G$. The third type is $v_{i1}\rar v_{k1}\rar v_{j1}\rar v_{i1}$, for some $i < j < k$, which also implies there is an edge $v_iv_j$ in $G$. Note that all three types of directed cycle of length 3 in $T$ contain an edge of the form $v_{j1}\rar v_{i1}$ where $i < j$. So we can conclude that there is an edge $v_{j1}\rar v_{i1}$ for some $i< j$ in $T$ if and only if there is an edge $v_iv_j$ in $G$. Therefore, for every vertex cover $W$ of size at most $\ell$ of $G$, $W^{'}$ = $\{v_{i1} \mid v_i \in W\}$ is a feedback vertex set of size at most $\ell$ in $T$.

    Let $W^{'}$ be a feedback vertex set of size at most $\ell$ of $T$. Define $W$ = $\{v_i \mid v_{ik}\in W^{'} $for $k\in \{1,2\}\}$. We prove that $W$ is a vertex cover of $G$ of size at most $\ell$ (could be much smaller). If $W$ is not a vertex cover of $G$, there is some edge $v_iv_j\in E(G-W)$, for some $i<j$. This implies, $\{v_{i1},v_{i2},v_{j1},v_{j2}\} \cap W^{'}$ = $\emptyset$ and therefore $v_{i1}\rar v_{i2}\rar v_{j1}\rar v_{i1}$ is a directed cycle in $T$-$W^{'}$. This contradicts that $W^{'}$ is a feedback vertex set of $T$.

    Given a graph $G$ = ($V$, $E$) and two of its vertex covers $A$ and $B$, each of size at most $\ell$, define two feedback vertex sets $A^{'}$ = $\{v_{i1} \mid v_i \in A\}$ and $B^{'}$ = $\{v_{i1} \mid v_i \in B\}$ of $T$ of size at most $\ell$. We see that there is a TAR reconfiguration sequence between vertex covers $A$ and $B$ of $G$ such that at each step we have at most $\ell$ tokens if and only if there is a TAR reconfiguration sequence between feedback vertex sets $A^{'}$ and $B^{'}$ of $T$ such that at each step we have at most $\ell$ tokens. The result follows from Theorem \ref{vertexcover}.
\end{proof}

\begin{corollary}
    For a tournament, deciding whether there exists a TAR reconfiguration sequence between two acyclic sets of size at least $\ell$ such that at each step we have at least $\ell$ tokens is PSPACE-complete.
\end{corollary}
\begin{proof}
    Let $T$ be a tournament. Since for each feedback vertex set $W$ of $T$, the set $V(T)\setminus W$ is an acyclic set of $T$ (and vice versa), the result follows from Theorem \ref{FBVS}.
\end{proof}

\section{\texorpdfstring{$D_4$}\ -free tournaments}\label{sec:d4}

 In this section, we use $T_n$, where $n$ = 2$p$+1 for $p\geq$ 1, to denote a tournament whose vertex-set can be partitioned into non-empty subsets $I_1$, $I_2$,\dots, $I_{2p+1}$, such that each $I_j$ induces a transitive tournament and all edges between $I_j$ and $I_l$ are directed from $I_j$ to $I_l$, for all $l\in \{j+1\ (\textnormal{mod}\ 2p+1), j+2\ (\textnormal{mod}\ 2p+1),\dots,j+p\ (\textnormal{mod}\ 2p+1)\}$. Given two tournaments $G$ and $H$, we use $F(G, H)$ to denote the tournament obtained from the disjoint union of $G$ and $H$ by adding an edge $u\rar v$ from every vertex $u\in V(G)$ to every vertex $v\in V(H)$.

 \begin{figure}[htbp]
\centering
\begin{tikzpicture}[scale=1.5]
\node[vertex] (v1) at (45:1) {};
\node[vertex] (v2) at (135:1) {};
\node[vertex] (v3) at (225:1) {};
\node[vertex] (v4) at (315:1) {};
\draw[edge] (v1) to (v2);
\draw[edge] (v1) to (v3);
\draw[edge] (v2) to (v3);
\draw[edge] (v4) to (v2);
\draw[edge] (v3) to (v4);
\draw[edge] (v1) to (v4);
\end{tikzpicture}
\caption{The tournament $D_4$}\label{fig:d4}
\end{figure}
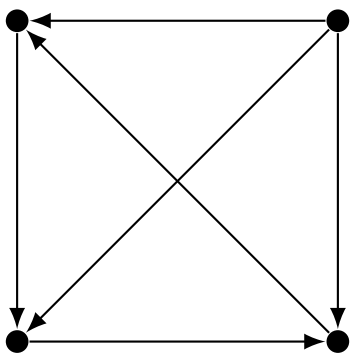

\begin{theorem}[\cite{Liu}]\label{thm:str-D4}
    A tournament $G$ is $D_4$-free if and only if it is isomorphic to $T_n$ or to $F(T_n, I)$, where $n\geq 1$ is odd, and $I$ is a transitive tournament.
\end{theorem}

 First we will prove some results on tournaments $T_n$, where $n = 2p$+1 for some $p\ge$ 1. In this section, we assume all subscripts are (mod 2$p$+1). We say that we can reach an acyclic set $A$ from an acyclic set $B$ under TS if there exists a token sliding sequence from $B$ to $A$.

A \emph{segment of $T_n$} is a set $S_j$ = $I_j \cup \dots \cup I_{j+p}$, for some $j\in \{1,\dots,2p+1\}$. Since by the definition of $T_n$ each $I_l$ is acyclic, every segment is also acyclic and admits a standard ordering. We think of a transitive tournament as being ordered from left to right. If a segment contains at least $k$ vertices, then the \emph{right $k$-extreme set} of a segment is the $k$ rightmost vertices in its standard ordering and the \emph{left $k$-extreme set} of a segment is the $k$ leftmost vertices in its standard ordering; if a segment does not contain $k$ vertices, then it has no right $k$-extreme set or no left $k$-extreme set. The right and left $k$-extreme sets of a segment are acyclic sets. As usual $|I_{j}|$ denotes the number of vertices in $I_j$.

Note that, under TS, we can reach any $k$-acyclic set of a segment from its left $k$-extreme set and we can reach the right $k$-extreme set of a segment from any of its $k$-acyclic sets.

A segment $S_j$ is called \emph{$k$-forward compatible} for a given $k\ge$ 1 if
\begin{equation*}
    |I_{j+1}| + |I_{j+2}| +\dots+ |I_{j+p}| \geq k.
\end{equation*}
Note that if a segment $S_j$ is $k$-forward compatible, then $S_j \cap S_{j+1}$ contains a $k$-acyclic set. Moreover, the right $k$-extreme set of $S_j$ is contained in $S_{j+1}$. Thus it follows that if a segment $S_{j+1}$ does not contain a $k$-acyclic set, then the segment $S_j$ is not $k$-forward compatible.

\begin{lemma}\label{forward-left}
    Consider a tournament $T_n$, where $n = 2p$+1 for some $p\ge$ 1. If a segment $S_j$ of $T_n$ is $k$-forward compatible, then we can reach the left $k$-extreme set of $S_{j+1}$ from the left $k$-extreme set of $S_{j}$ under TS.
\end{lemma}
\begin{proof}
    Assume the hypothesis. Since $S_j$ is $k$-forward compatible, $|I_{j+1}| + |I_{j+2}| +\dots+ |I_{j+p}| \geq k$, and thus the left $k$-extreme set of $S_{j+1}$ is also in $S_j$. Since we can reach any $k$-acyclic set of a segment from its left $k$-extreme set under TS, we can reach the left $k$-extreme set of $S_{j+1}$ from the left $k$-extreme set of $S_{j}$ under TS.
\end{proof}

\begin{lemma}\label{forward-right}
    Consider a tournament $T_n$, where $n = 2p$+1 for some $p\ge$ 1. If a segment $S_j$ of $T_n$ is $k$-forward compatible, then we can reach the right $k$-extreme set of $S_{j+1}$ from the right $k$-extreme set of $S_{j}$ under TS.
\end{lemma}
\begin{proof}
    Assume the hypothesis. Given $|I_{j+1}| + |I_{j+2}| +\dots+ |I_{j+p}| \geq k$, implies the right $k$-extreme set of $S_j$ is contained in $S_{j+1}$. Thus from the right $k$-extreme set of $S_{j}$ we can reach the right $k$-extreme set of $S_{j+1}$ under TS.
\end{proof}

A segment $S_j$ containing a $k$-acyclic set is called \emph{$k$-backward compatible} for a given $k\ge$ 1, if
\begin{align*}
|I_{j+p}| &= 1, \text{ or}\\
|I_{j+p}| &> 1 \text{ and } |I_{j+1}| + |I_{j+2}| +\dots+ |I_{j+p-1}| + 2 \geq k.
\end{align*}

Note that if a segment $S_{j}$ of $T_{n}$ is $k$-backward compatible but not $k$-forward compatible, then it must be the case that $|I_{j+p}|$ = 1.

\begin{lemma}\label{backward}
    Consider a tournament $T_n$, where $n = 2p$+1 for some $p\ge$ 1. Let segment $S_j$ of $T_n$ be $k$-backward compatible. From the right $k$-extreme set of $S_j$, we can reach the following sets under TS:
    \begin{itemize}
        \item[(a)] a $k$-acyclic set $A$ of $S_{j-1}$, which is the union of the left ($k$-1)-extreme set of $S_j$ and a vertex $v\in I_{j-1}$; and
        \item[(b)] the left $k$-extreme set of $S_{j}$. 
    \end{itemize}
\end{lemma}
\begin{proof}
     Assume the hypotheses. We will now describe a TS sequence from the right $k$-extreme set of $S_j$ to $A$ such that at each step we have tokens on some vertices of a segment of $T_n$. Thus at each step we have tokens on a $k$-acyclic set. We have two cases.\\
    \\
    \noindent
    \textbf{Case 1: Let $|I_{j+p}|$ = 1.}\\
    We prove that either the left $k$-extreme set of $S_j$ equals the right $k$-extreme set of $S_j$ or the left $k$-extreme set of $S_{j}$ is contained in $S_{j-1}$. Suppose the left $k$-extreme set of $S_j$ does not equal the right $k$-extreme set of $S_j$. Then it must be the case that $|I_{j}|$ + $|I_{j+1}|+\ldots$ + $|I_{j+p-1}| \ge k$. Therefore, the left $k$-extreme set of $S_{j}$ is contained in $S_{j-1}$.

    We now prove that from the right $k$-extreme set of $S_j$, we can reach the acyclic set $A$ under TS. Place tokens on every vertex of the right $k$-extreme set of $S_j$. If the left $k$-extreme set of $S_j$ equals the right $k$-extreme set of $S_j$, then slide the right most token, the one on $I_{j+p}$, to $v\in I_{j-1}$ and we are done, so we assume otherwise. The right $k$-extreme set of $S_j$ contains the one vertex of $I_{j+p}$. Slide the token on $I_{j+p}$ to $I_{j-1}$ and then to a vertex of the left ($k$-1)-extreme set of $S_j$. One by one, slide $k$-2 of the remaining tokens of the right $k$-extreme set of $S_j$, starting from the rightmost token: to $I_{j+p}$, to $I_{j-1}$, and then to the left ($k$-1)-extreme set of $S_j$. Slide the last token of the right $k$-extreme set of $S_j$ to $I_{j+p}$ and then to $v\in I_{j-1}$. We have reached the $k$-acyclic set $A$ of $S_{j-1}$.

    Now we prove that from the right $k$-extreme set of $S_j$, we can reach the left $k$-extreme set of $S_j$ under TS. If the left $k$-extreme set of $S_j$ equals the right $k$-extreme set of $S_j$, then we are done. So we assume otherwise. Since the left $k$-extreme set of $S_{j}$ is contained in $S_{j-1}$ and the acyclic set $A$ is the union of the left ($k$-1)-extreme acyclic set of $S_j$ and a vertex $v\in I_{j-1}$, it is easy to see that from $A$ we can reach the left $k$-extreme set of $S_j$ under TS.  \\
    \\
    \noindent
    \textbf{Case 2: Let $|I_{j+p}| > 1$.}\\
    Since $S_j$ is $k$-backward compatible, by definition we have $|I_{j+1}| + |I_{j+2}| +\dots+ |I_{j+p-1}| + 2 \geq k$ and thus the right $k$-extreme set of $S_j$ is also in $S_{j+1}$. Hence $S_j$ is $k$-forward compatible. Note that, rearranging $|I_{j+1}| +\dots+ |I_{j+p-1}| + 2 \geq k$, we obtain $|I_{j+1}| +\dots+ |I_{j+p-1}| \geq k-2$, which means that the left ($k$-2)-extreme set of $S_{j+1}$ is contained in $S_{j-1} \cap S_{j}$.

    Place tokens on every vertex of the right $k$-extreme set of $S_j$. Slide $k$-2 tokens one by one starting from the leftmost token: to $I_{j+p+1}$, to $I_j$, and then to vertices of the left ($k$-2)-extreme set of $S_{j+1}$. To see that this set of moves is valid, we note that when we slide a token on the right $k$-extreme set of $S_j$ to $I_{j+p+1}$ every token is in $S_{j+1}$, then we slide the token on $I_{j+p+1}$ to $I_j$ after which every token is in $S_{j}$, and then we slide the token on $I_j$ to one of the vertices of the left ($k$-2)-extreme set of $S_{j+1}$ (which is contained in $S_{j}$). Therefore, at each step, all tokens are on the vertices of some segment of $T_n$ which induces an acyclic subtournament and this implies that these are a set of valid moves. After the execution of these moves, we now have $k$-2 tokens on the left ($k$-2)-extreme set of $S_{j+1}$ (which is contained in $S_{j-1}$) and two tokens on some vertices of $I_{j+p}$.

    Slide one of the tokens on $I_{j+p}$ to $I_{j+p+1}$ and then to the leftmost vertex in $I_j$. Suppose $|I_{j}|$ = 1, then slide the last token on $I_{j+p}$ to a vertex of $I_{j-1}$ contained in the set $A$ to reach the acyclic set $A$.

    Suppose $|I_{j}| \neq$ 1. Then slide the last token on $I_{j+p}$ to a vertex $I_{j-1}$ and then to a vertex of $I_{j}$. At this point we have two tokens on $I_{j}$ and ($k$-2) tokens on the left ($k$-2)-extreme set of $S_{j+1}$ which is contained in $S_{j-1} \cap S_{j}$. Do the following: slide $|I_{j}|$-2 tokens from the left ($k$-2)-extreme set of $S_{j+1}$ one by one starting from the rightmost token to $I_{j+p}$, to $I_{j-1}$, and then to a vertex of $I_{j}$ without a token. When this is completed, we have reached the left $k$-extreme set of $S_{j}$. Then to reach the acyclic set $A$, slide the token on the rightmost vertex of the left $k$-extreme set of $S_{j}$, to $I_{j+p}$, then to the vertex of $A$ in $I_{j-1}$. At each step we have all tokens on the vertices of $S_{j}$ or $S_{j-1}$, which proves we have made a valid set of moves.
\end{proof}

\begin{corollary}\label{Cor:back}
    Consider a tournament $T_n$, where $n = 2p$+1 for some $p\ge$ 1. Suppose $S_j$ is a segment of $T_n$ which is $k$-backward compatible. Then we can reach the right $k$-extreme set of $S_{j-1}$ from the right $k$-extreme set of $S_{j}$ under TS.
\end{corollary}
\begin{proof}
    Assume the hypothesis. By Lemma \ref{backward}, from the right $k$-extreme set of $S_{j}$ we can reach a $k$-acyclic set $A$ of $S_{j-1}$. From $A$, it is obvious that we can reach the right $k$-extreme set of $S_{j-1}$.
\end{proof}

Now we will establish conditions for which the reconfiguration graph of $k$-acyclic sets of $T_n$ under TS is strongly connected. We will consider different cases. In Lemma \ref{1-ind-set}, we consider the case where $T_n$ has only one segment that contains a $k$-acyclic set. In Lemma \ref{all-ind-set}, we consider the case where all segments of $T_n$ are $k$-forward compatible. In Lemma \ref{all-back-ind-set}, we consider the case where every segment of $T_n$ is $k$-backward compatible. In Lemma \ref{some-ind-set}, we consider the case where $T_n$ has a segment that is not $k$-forward compatible and another segment that is not $k$-backward compatible.

\begin{lemma}\label{1-ind-set}
    Consider a tournament $T_n$, where $n = 2p$+1 for some $p\ge$ 1. Let $S_j$ be the only segment of $T_n$ containing a $k$-acyclic set. The reconfiguration graph of $k$-acyclic sets of $T_n$ under TS is strongly connected if and only if $k$ = $|S_j|$.
\end{lemma}
\begin{proof}
    Assume the hypothesis. If $k$ = $|S_j|$, then there would be only one $k$-acyclic set in $T_n$, and thus the reconfiguration graph is strongly connected. If $k \neq |S_j|$, then since $k < |S_j|$, there are at least two $k$-acyclic sets in $S_j$. Place the tokens on every vertex of the right $k$-extreme set of $S_j$. Suppose first that $|I_{j+p}|$ = 1; then we can slide the token on $I_{j+p}$ to $I_{j-1}$, contradicting that $S_{j-1}$ does not have a $k$-acyclic set. So we assume that $|I_{j+p}| \ge$ 2. Then the right $k$-extreme set of $S_j$ must contain a vertex from $I_j$, since otherwise $S_{j+1}$ would contain a $k$-acyclic set, a contradiction.
    We cannot slide the token on $I_j$ to some $I_l$, $l \in \{j+1,\dots, j+p\}$, as all vertices in $I_l$ have tokens. So, to slide any token it must be from some $I_l$, where $l \in \{j+1,\dots, j+p\}$, to some $I_m$, where $m \in \{j+p+1,\dots, j-1\}$. But in this case, a vertex in $I_j$, a vertex in $I_m$, and a vertex in $I_{j+p}$ with tokens induce a directed cycle and thus do not form an acyclic set. Therefore we conclude that we cannot reach any other $k$-acyclic set from the right $k$-extreme set of $S_j$ under TS. Thus the reconfiguration graph of $k$-acyclic sets of $T_n$ under TS is not strongly connected if $k\neq |S_j|$.
\end{proof}

\begin{lemma}\label{all-ind-set}
    Consider a tournament $T_n$, where $n = 2p$+1 for some $p\ge$ 1. If all segments of $T_n$ are $k$-forward compatible, then the reconfiguration graph of $k$-acyclic sets of $T_n$ under TS is strongly connected.
\end{lemma}
\begin{proof}
    Assume the hypothesis. Let $A$ be any $k$-acyclic set of some segment $S_j$ = $I_j$ $\cup I_{j+1} \cup \dots \cup I_{j+p}$ of $T_n$. Then it is obvious that starting from $A$ we can reach the right $k$-extreme set of $S_j$, say $B$. Let $m \in \{j, j+1,\ldots,j+p\}$ such that $B\subseteq I_{m} \cup I_{m+1} \cup\ldots \cup I_{j+p}$ and $B\not\subseteq I_{m+1}\cup I_{m+2} \cup\ldots\cup I_{j+p}$. Place tokens on each vertex of $B$. Since, $S_{m}$ is $k$-forward compatible, $|I_{m+1}| + |I_{m+2}| +\dots+ |I_{m+p}| \ge k$. This implies that the left $k$-extreme set of $S_{m+1}$ is contained in $S_m$. Thus starting from $B$ we can slide the tokens on $I_{m}$, one by one, to the left most vertex of $S_{m+1}$ that does not contain a token. Thus, starting from $B$ we can reach the left $k$-extreme set of $S_{m+1}$.

    Since every segment of $T_{n}$ is $k$-forward compatible, by applying Lemma \ref{forward-left} repeatedly, we can reach the left $k$-extreme set of any segment in $T_n$ under TS. This implies that starting from any $k$-acyclic set $A$ of $T_n$, we can reach the left $k$-extreme set of any segment in $T_n$ under TS. We conclude that starting from $A$, we can reach any $k$-acyclic set of $T_n$ under TS. This proves that the reconfiguration graph of $k$-acyclic sets of $T_n$ under TS is strongly connected.
\end{proof}

\begin{lemma}\label{all-back-ind-set}
    Consider a tournament $T_n$, where $n = 2p$+1 for some $p\ge$ 1. If all segments of $T_n$ are $k$-backward compatible, then the reconfiguration graph of $k$-acyclic sets of $T_n$ under TS is strongly connected.
\end{lemma}
\begin{proof}
    Assume the hypothesis. Consider any $k$-acyclic set of some segment $S_j$ of $T_n$. It is obvious that we can reach the right $k$-extreme set of $S_j$, say $B$. Then, by Lemma \ref{backward}, from $B$ we can reach:
    \begin{itemize}
        \item[(a)] an acyclic set $A$ of $S_{j-1}$, which is the union of the left ($k$-1)-extreme acyclic set of $S_j$ and a vertex $v\in I_{j-1}$ under TS, and
        \item[(b)] the left $k$-extreme set of $S_{j}$.
    \end{itemize}


    Also, by Corollary \ref{Cor:back}, from $A$ we can reach the right $k$-extreme set of $S_{j-1}$ under TS. Since $S_{j-1}$ is $k$-backward compatible, by applying the same logic explained above, starting from the right $k$-extreme set of $S_{j-1}$ we can reach the left $k$-extreme set of $S_{j-1}$. This proves, if $S_j$ and $S_{j-1}$ are $k$-backward compatible, then starting from any $k$-acyclic set of $S_j$ we can reach the left $k$-extreme set of $S_{j-1}$ under TS.

    Since every segment of $T_n$ is $k$-backward compatible, we conclude that starting from any $k$-acyclic set of $T_n$ we can reach the left $k$-extreme set of any segment $S_i$ under TS. It follows that the reconfiguration graph of $k$-acyclic sets of $T_n$ under TS is strongly connected.
\end{proof}

\begin{lemma}\label{some-ind-set}
    Consider a tournament $T_n$, where $n = 2p$+1 for some $p\ge$ 1. Suppose $T_n$ contains a segment $S_i$ that is not $k$-forward compatible and suppose there is a segment $S_j$ that is not $k$-backward compatible, where $i\neq j$. The reconfiguration graph of $k$-acyclic sets of $T_n$ under TS is strongly connected if the following conditions hold.
    \begin{align*}
        (i)\ S_a &\text{ does not contain a $k$-acyclic set for all } a\in \{i+1, i+2, \ldots, j-1\},\\
        (ii)\ S_{l} &\text{ is both $k$-forward and $k$-backward compatible, for all } l \in \{j+1,j+2,\ldots, i-1\}, \text{ and}\\
        (iii)\ S_j &\text{ is $k$-forward compatible and } |I_{i+p}| = |I_{j}| = 1.
    \end{align*}
\end{lemma}

\begin{proof}
    Assume the hypotheses. Starting from the left $k$-extreme set of $S_j$, by Lemma \ref{forward-left}, we can reach the left $k$-extreme set of any segment $S_b$, where $b \in \{j, j+1, \ldots, i\}$, under TS, and thus we can reach any $k$-acyclic set of $S_b$. Similarly, for each $l \in \{j, j+1, \ldots, i-1\}$, starting from any $k$-acyclic set of $S_l$ we can reach the right $k$-extreme set of $S_l$ and since $S_l$ is $k$-forward compatible, by repeatedly applying Lemma \ref{forward-right}, we can reach the right $k$-extreme set of $S_i$ under TS. It remains to prove that there is a path from the right $k$-extreme set of $S_i$ to the left $k$-extreme set of $S_j$ under TS. Note that, since $|I_{i+p}|$ = 1, the segment $S_i$ is $k$-backward compatible.

    Given that $S_l$ is $k$-backward compatible for each $l \in \{i, i-1,\dots, j+1\}$, starting from the right $k$-extreme set of $S_{i}$, by repeatedly applying Corollary \ref{Cor:back}: we reach the right $k$-extreme set of $S_{i-1}$, then the right $k$-extreme set of $S_{i-2}, \ldots$, and then the right $k$-extreme set of $S_{j+1}$. From the right $k$-extreme set of $S_{j+1}$, by Lemma \ref{backward}, we reach a $k$-acyclic set $A$ of $S_{j}$ under TS, which is the union of the left ($k$-1)-extreme acyclic set of $S_{j+1}$ and a vertex $v\in I_{j}$. But since $|I_{j}|$ = 1, $A$ is the left $k$-extreme set of $S_{j}$.

\end{proof}

In the above lemmas we proved sufficient conditions for the reconfiguration graph of $k$-acyclic sets of $T_n$ to be strongly connected. Now we will prove a result on $D_4$-free graphs. From Theorem \ref{thm:str-D4} \cite{Liu}, a tournament is $D_4$-free if and only if it is isomorphic to $T_n$ or to $F(T_n, I)$, where $n\geq 1$ is odd, and $I$ is a transitive tournament. Recall that $F(T_n, I)$ denotes the tournament obtained from the disjoint union of $T_n$ and a transitive tournament $I$ by adding an edge $u\rar v$ from every vertex $u\in V(T_n)$ to every vertex $v\in V(I)$.

\begin{theorem}
    Let $G$ be a $D_4$-free tournament isomorphic to $F(T_n, I)$, where $n\geq 1$ is odd, and $I$ is a transitive tournament. The reconfiguration graph of the $k$-acyclic sets of $G$ under TS is strongly connected if and only if the size of the maximum acyclic set in $T_n$ is at most $k$-$|I|$ and the reconfiguration graph of the $(k$-$|I|)$-acyclic sets of $T_n$ under TS is strongly connected.
\end{theorem}
\begin{proof}
    Let $G$ be a $D_4$-free tournament isomorphic to $F(T_n, I)$, where $n\geq 1$ is odd, and let $I$ be a transitive tournament. Let ($v_1$,$v_2,\dots$, $v_q$) be the standard ordering of vertices in $I$. Assume that the size of the maximum acyclic set in $T_n$ is at most $k$-$|I|$ and the reconfiguration graph of the ($k$-$|I|$)-acyclic sets of $T_n$ under TS is strongly connected. If the size of the maximum acyclic set in $T_n$ is less than $k$-$|I|$, then there are no $k$-acyclic sets in $G$ and the result is trivial. So we assume that the size of the maximum acyclic set in $T_n$ is equal to $k$-$|I|$. Then every $k$-acyclic set in $G$ contains every vertex of $I$ and a set of $k$-$|I|$ vertices of $T_n$. Since there is only one acyclic set of size $|I|$ in $I$ and the reconfiguration graph of the ($k$-$|I|$)-acyclic sets of $T_n$ under TS is strongly connected, it is easy to see that the reconfiguration graph of the $k$-acyclic sets of $G$ under TS is strongly connected.

    Now assume that the size of the maximum acyclic set in $T_n$ is more than $k$-$|I|$ or the reconfiguration graph of the ($k$-$|I|$)-acyclic sets of $T_n$ under TS is not strongly connected. If the size of the maximum acyclic set in $T_n$ is more than $k$-$|I|$, then choose two $k$-acyclic sets in $G$, say $A$ and $B$, such that $v_q\notin A$ but $v_q \in B$, where $v_q \in I$. Now place a token on every vertex of $B$. Since $I$ is a transitive tournament and every edge between $T_n$ and $I$ is directed from $T_n$ to $I$, we can see that we can not slide the token on $v_q$ to any other vertex in $G$ under TS. Thus there is no directed path from $B$ to $A$ in the reconfiguration graph of the $k$-acyclic sets of $G$ under TS.

    Let $k$-$|I|$ be the size of the maximum acyclic set in $T_n$. Then every $k$-acyclic set in $G$ contains every vertex in $I$. If the reconfiguration graph of the ($k$-$|I|$)-acyclic sets of $T_n$ under TS is not strongly connected, then there exist two ($k$-$|I|$)-acyclic sets in $T_n$, say $A^{'}$ and $B^{'}$, such that there is no directed path from $A^{'}$ to $B^{'}$ in the reconfiguration graph of the ($k$-$|I|$)-acyclic sets of $T_n$ under TS. Since every $k$-acyclic set in $G$ contains every vertex in $I$, it is easy to see that there is no directed path from $A^{'}\cup I$ to $B^{'}\cup I$ in the reconfiguration graph of the $k$-acyclic sets of $G$ under TS.
\end{proof}

\section{\texorpdfstring{$U_5$}\ -free tournaments}\label{sec:u5}

\begin{figure}[htbp]
\centering
\subfloat[$T_5^{'}$]{
\begin{tikzpicture}[scale=1.5]
\node[vertex] (v1) at (90:1) {};
\node[vertex] (v2) at (162:1) {};
\node[vertex] (v3) at (234:1) {};
\node[vertex] (v4) at (306:1) {};
\node[vertex] (v5) at (18:1) {};
\draw[edge] (v1) to (v2);
\draw[edge] (v1) to (v3);
\draw[edge] (v2) to (v3);
\draw[edge] (v2) to (v4);
\draw[edge] (v3) to (v4);
\draw[edge] (v3) to (v5);
\draw[edge] (v4) to (v5);
\draw[edge] (v4) to (v1);
\draw[edge] (v5) to (v1);
\draw[edge] (v5) to (v2);
\end{tikzpicture}
} \hspace{1.5cm}
\subfloat[$U_5$]{
\begin{tikzpicture}[scale=1.5]
\node[vertex] (v1) at (90:1) {};
\node[vertex] (v2) at (162:1) {};
\node[vertex] (v3) at (234:1) {};
\node[vertex] (v4) at (306:1) {};
\node[vertex] (v5) at (18:1) {};
\draw[edge] (v2) to (v1); 
\draw[edge] (v1) to (v3);
\draw[edge] (v2) to (v3);
\draw[edge] (v2) to (v4);
\draw[edge] (v3) to (v4);
\draw[edge] (v3) to (v5);
\draw[edge] (v4) to (v5);
\draw[edge] (v4) to (v1);
\draw[edge] (v5) to (v1);
\draw[edge] (v5) to (v2);
\end{tikzpicture}
}
\caption{}\label{fig:u5}
\end{figure}

Let $T$ be a tournament. A subset $S\subseteq V(T)$ is said to be \emph{homogeneous} if for all $v\in V(T)\setminus S$ all edges between $v$ and vertices of $S$ are either directed from $v$ to vertices of $S$ or from vertices of $S$ to $v$. A homogeneous set of a tournament $T$ is said to be \emph{non-trivial} if $1 < |S| < |V(T)|$. A tournament is said to be \emph{prime} if it has no non-trivial homogeneous sets. Tournaments $T_5^{'}$ and $U_5$ are shown in Figure \ref{fig:u5}. First we will see a structural result on prime $T_5^{'}$-free and $U_5$-free tournaments.

\begin{theorem}[\cite{Gliu}] \label{thm:liu} 
    Let $G$ be a prime tournament. Then $G$ is $T_5^{'}$-free and $U_5$-free if and only if $V(G)$ can be partitioned into sets $X$, $Y$, $Z$, such that $X\cup Y$, $Y\cup Z$, and $Z\cup X$ are transitive.
\end{theorem}

\begin{figure}[htbp]
\centering
\begin{tikzpicture}[scale=1]

    \foreach \i in {1,2,3,4,5}
{
    \foreach \j in {1,2,3,4}
\node (x\i\j) [vertex] at (\i,\j) {};
}

\node at (0.5,1) (blabel) {$X$};
\node at (0.5,2) (blabel) {$Z$};
\node at (0.5,3) (blabel) {$Y$};
\node at (0.5,4) (blabel) {$X$};

\foreach \j in {2,3,4}
   {\draw[edge] (x1\j) to (x1\the\numexpr\j-1); \draw[edge] (x1\j) to (x2\the\numexpr\j-1);\draw[edge] (x1\j) to (x3\the\numexpr\j-1);\draw[edge] (x1\j) to (x4\the\numexpr\j-1);\draw[edge] (x1\j) to (x5\the\numexpr\j-1);
   \draw[edge] (x2\j) to (x1\the\numexpr\j-1); \draw[edge] (x2\j) to (x2\the\numexpr\j-1);\draw[edge] (x2\j) to (x3\the\numexpr\j-1);\draw[edge] (x2\j) to (x4\the\numexpr\j-1);\draw[edge] (x2\j) to (x5\the\numexpr\j-1);
   \draw[edge] (x3\j) to (x2\the\numexpr\j-1);\draw[edge] (x3\j) to (x3\the\numexpr\j-1);\draw[edge] (x3\j) to (x4\the\numexpr\j-1);\draw[edge] (x3\j) to (x5\the\numexpr\j-1);
   \draw[edge] (x4\j) to (x3\the\numexpr\j-1);\draw[edge] (x4\j) to (x4\the\numexpr\j-1);\draw[edge] (x4\j) to (x5\the\numexpr\j-1);
   \draw[edge] (x5\j) to (x4\the\numexpr\j-1);\draw[edge] (x5\j) to (x5\the\numexpr\j-1);
   }

\end{tikzpicture}
\caption{The tournament $G(5,1)$. We have drawn only those edges which are directed from $X$ to $Y$, $Y$ to $Z$, and $Z$ to $X$ for better visualization.}\label{fig:gnr}
\end{figure}
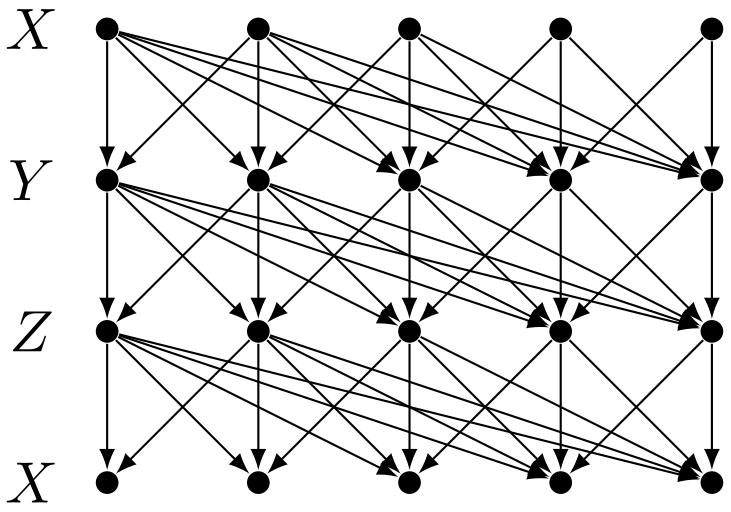

We will consider a special case of the tournaments described in Theorem \ref{thm:liu}. For $n\geq 1$ and $0\le r < n$, $G(n,r)$ denotes a tournament whose vertex-set can be be partitioned into sets $X$, $Y$, $Z$, where $X$ = $\{x_1, x_2,\dots, x_n\}$, $Y$ = $\{y_1, y_2,\dots, y_n\}$, and $Z$ = $\{z_1, z_2,\dots, z_n\}$, and edges between vertices of $X$ and $Y$ are directed from $x_i$ to $y_j$ if and only if $i-r \le j$, and similarly between vertices of $Y$ and $Z$, and between vertices of $Z$ and $X$. See Figure \ref{fig:gnr} for a example of such a tournament. Note that $X\cup Y$, $Y\cup Z$, and $Z\cup X$ all induce transitive subtournaments. The standard ordering of vertices in the subtournament induced by $X\cup Y$ is $x_1$, $x_2$,\ldots, $x_{r+1}$, $y_1$, $x_{r+2}$, $y_2$, $x_{r+3}$, $y_3$, $x_{r+4}$,\ldots, $y_{n-r-1}$, $x_n$, $y_{n-r}$, $y_{n-r+1}$, $y_{n-r+2}$,\ldots, $y_n$.

If $k\leq$ 2$n$, then the \emph{leftmost acyclic set} of size $k$ of $X\cup Y$ is the $k$ leftmost vertices in its standard ordering and the \emph{rightmost acyclic set} of size $k$ of $X\cup Y$ is the $k$ rightmost vertices in its standard ordering. The leftmost and the rightmost acyclic sets of size $k$ of $Y\cup Z$ and $Z\cup X$ are defined similarly. Suppose $k\ge 2n$, then any $k$-set of the vertex set of $G(n,r)$ will contain vertices from all three sets $X$, $Y$, and $Z$. We can easily verify that, in $G(n,r)$ for $n\geq 1$ and $0\le r < n$, there is no acyclic set of size $k > 2n$. Thus from now on we assume that $k\le 2n$. \\

Note that if $n$ = 1, then $G(n,r)$ is isomorphic to the directed cycle $x\rar y\rar z\rar x$ whose reconfiguration graph of acyclic sets of size $k$ under TS is strongly connected if and only if $k \le$ 2. 
On the other hand, suppose $n\ge 2$ and $r$ = 0; a token placed on the vertex $x_n$ can only be slid to $y_n$, then to $z_n$, and then back to $x_n$. Thus, for $G(n,r)$ where $n\ge 2$ and $r$ = 0, the reconfiguration graph of acyclic sets of size $k$ under TS is not strongly connected even when $k$ = 1. Thus we will only focus on the case when $n\ge 2$ and $0< r < n$.

For the tournament $G(n,r)$, with $n\geq 2$ and $1\le r < n$, we define the \emph{complement of} $G(n,r)$ as the tournament $G^{c}(n,r)$ which is obtained from $G(n,r)$ by reversing the direction of every edge.

\begin{proposition}\label{prop:iso}
    Let $G(n,r)$ be a tournament for some $n\geq 2$ and $1\le r < n$. Then $G(n,r)$ is isomorphic to its complement $G^{c}(n,r)$.
\end{proposition}

\begin{proof}
    Let $G(n,r)$ be a tournament for some $n\geq 2$ and $1\le r < n$. Let $G^{c}(n,r)$ be the complement of $G(n,r)$. Partition the vertex-set of $G^{c}(n,r)$ into $X^{'}$, $Y^{'}$, and $Z^{'}$ such that, for all $i\in [n]$, $X^{'}$ = $\bigcup \{x_{i}^{'}\}$ where $x_{i}^{'}$ = $y_{n+1-i}$, $Y^{'}$ = $\bigcup \{ y_{i}^{'}\}$ where $y_{i}^{'}$ = $x_{n+1-i}$, and $Z^{'}$ = $\bigcup \{ z_{i}^{'}\}$ where $z_{i}^{'}$ = $z_{n+1-i}$. Clearly, $X^{'}\cup Y^{'}$, $Y^{'}\cup Z^{'}$, and $Z^{'}\cup X^{'}$ are transitive in $G^{c}(n,r)$. To prove that $G(n,r)$ is isomorphic to its complement $G^{c}(n,r)$, we need to show that edges between $X^{'}$ and $Y^{'}$ are directed from $x_{p}^{'}$ to $y_{q}^{'}$ if and only if $p-r \le q$, and similarly between $Y^{'}$ and $Z^{'}$, and between $Z^{'}$ and $X^{'}$.

    We prove that edges between $X^{'}$ and $Y^{'}$ are directed from $x_{p}^{'}$ to $y_{q}^{'}$ if and only if $p-r\le q$. The proof is similar for edges between $Y^{'}$ and $Z^{'}$ and between $Z^{'}$ and $X^{'}$.\\
    In $G(n,r)$, $x_{i}\rar y_{j}$ if and only if $i-r \le j$.\\
    In $G^{c}(n,r)$, $y_{j}\rar x_{i}$ if and only if $i-r \le j$. \\
    In $G^{c}(n,r)$, $y_{n+1-p}\rar x_{n+1-q}$ if and only if $p-r \le q$, where $q = n$+1-$i$ and $p = n$+1-$j$.\\
    In $G^{c}(n,r)$, $x_{p}^{'}\rar y_{q}^{'}$ if and only if $p-r \le q$.
\end{proof}

Note that a directed cycle in $G(n,r)$ would also be a directed cycle in $G^{c}(n,r)$ (with opposite orientation). Thus if $A$ is an acyclic set in $G(n,r)$, then $A$ is also an acyclic set in $G^{c}(n,r)$.



The tournament $G(n,r)$ is strongly connected and thus if $k\le 2$ then the reconfiguration graph of $k$-acyclic sets under TS is also strongly connected. The set $X\cup Y$ induces a transitive subtournament in $G(n,r)$ with standard ordering $x_1$, $x_2$, $\ldots$, $x_{r+1}$, $y_1$, $x_{r+2}$, $y_2$, $x_{r+3}$, $y_3,\ldots,x_{n}$, $y_{n-r}$, $y_{n-r+1}$, $\ldots$,$y_{n}$. Thus the leftmost acyclic set of size $k$ of $X \cup Y$ is of the form $\{x_1$, $x_2$, $\ldots$, $x_{r+1}$, $y_1$, $x_{r+2}$, $y_2,\ldots$, $x_{i}$,$y_{i-r}\}$ or of the form $\{x_1$, $x_2$, $\ldots$, $x_{r+1}$, $y_1,x_{r+2},y_2,\ldots,y_{i-r-1}$,$x_{i}\}$, and the rightmost acyclic set of size $k$ of $X\cup Y$ is of the form $\{x_i$, $y_{i-r}$, $x_{i+1}$, $\dots,x_{n}$, $y_{n-r}$, $y_{n-r+1}$, $\dots$, $y_n\}$ or of the form $\{y_{i-r-1}$, $x_{i}$, $y_{i-r}$, $x_{i+1}$, $\dots$, $x_{n}$, $y_{n-r}$, $y_{n-r+1}$, $\dots$, $y_n\}$, for some $i\le n$. Note that if $k> 2n$, then there is no $k$-acyclic set in $G(n,r)$.
We first prove that if $k> 2n-3r+1$ then the reconfiguration graph of $k$-acyclic sets under TS is not strongly connected.

\begin{lemma}\label{lem:not-strongly-connected}
    Let $G(n,r)$ be a tournament for some $n\geq 2$ and $1\le r < n$. If one of the following conditions hold, then the reconfiguration graph of $k$-acyclic sets under TS is not strongly connected:
    \begin{itemize}[topsep = 0pt, noitemsep]
        \item $r < n/2$ and $k> 2n-3r+1$, or
        \item $r\ge n/2$ and $k > r+1$.
    \end{itemize}
\end{lemma}
\begin{proof}
    Let $G(n,r)$ be a tournament for some $n\geq 2$ and $1\le r < n$. Place tokens on each vertex of the rightmost acyclic set of size $k$ of $X\cup Y$, say $A$. Suppose $r < n/2$ and $k> 2n-3r+1$. Then $A$ contains each vertex $x_p$, $p\ge 2r$ and each vertex $y_q$, $q\ge r$. On the other hand, suppose $r\ge n/2$ and $k > r+1$. Then $A$ contains the vertex $x_n$ and each vertex $y_q$, $q\ge n-r$. In particular, in this case $A$ contains all out-neighbours of $x_n$. We prove that in each case we cannot slide any token, i.e., there are no valid token sliding steps.

    Since we have placed tokens on each vertex of the rightmost acyclic set of size $k$ of $X \cup Y$, the only valid TS step would be to slide a token from a vertex in $A$ to some vertex in $Z$, say $z_l$ where $1\le l\le n$. However, then for some $p\in \{l+2r-1$, $l+2r$, $n-1$, $n\}$ we create a directed cycle $x_p \rar y_{p-r} \rar z_l \rar x_p$ with a token on every vertex. For example, when $l = 1$, we create a directed cycle $x_{2r} \rar y_{r} \rar z_1 \rar x_{2r}$ or $x_{2r+1} \rar y_{r+1} \rar z_1 \rar x_{2r+1}$ with a token on every vertex. Thus we cannot slide any token on the vertices of the rightmost acyclic set of size $k$ of $X\cup Y$.
\end{proof}

\begin{proposition}\label{prop:1}
    Let $G(n,r)$ be a tournament for some $n\geq 2$ and $1\le r < n$. Let $k\le 2n$ be a positive integer. Let $A$ be the leftmost acyclic set of size $k$ of $X\cup Y$ and let $B$ be the rightmost acyclic set of size $k$ of $X\cup Y$. Then, under TS, from $A$ we can reach any acyclic set of size $k$ of $X\cup Y$, and from any acyclic set of size $k$ of $X\cup Y$ we can reach the acyclic set $B$.
\end{proposition}
\begin{proof}
    Assume the hypothesis. Note that $X\cup Y$ induces a transitive tournament with the standard ordering $x_1$,$x_2$,$\ldots$,$x_{r+1},y_1,x_{r+2},y_2,x_{r+3},y_3,\ldots,x_{n}$,$y_{n-r}$,$y_{n-r+1}$,$\ldots$,$y_{n}$. Thus from the leftmost acyclic set of size $k$ of $X\cup Y$ we can reach any acyclic set of size $k$ of $X\cup Y$ under TS without sliding the token to any vertex of $Z$. Similarly, from any acyclic set of size $k$ of $X\cup Y$ we can reach the rightmost acyclic set of size $k$ of $X\cup Y$ under TS without sliding the token to any vertex of $Z$.
\end{proof}

Similar to the proof of Proposition \ref{prop:1}, we can also prove that from the leftmost acyclic set of size $k$ of $Y\cup Z$ ($Z\cup X$) we can reach any acyclic set of size $k$ of $Y\cup Z$ ($Z\cup X$) under TS without sliding the token to any vertex of $X$ ($Y$). Similarly, from any acyclic set of size $k$ of $Y\cup Z$ ($Z\cup X$) we can reach the rightmost acyclic set of size $k$ of $Y\cup Z$ ($Z\cup X$) under TS without sliding the token to any vertex of $X$ ($Y$).

We will now look into other TS steps which would help us to reach an acyclic set of $X\cup Y$ from an acyclic set of $Y\cup Z$ or $Z \cup X$. However, we shall first look at some other properties of $G(n,r)$ that would help us in determining different TS steps.

\begin{lemma}\label{cycle1}
    Let $G(n,r)$ be a tournament for some $n\geq 2$ and $1\le r < n$. If there is a directed cycle in $G(n,r)$, then there is a directed cycle of the form $x_i \rar y_j \rar z_l \rar x_i$, where $i-r \le j\le i+2r$ and $i-2r\le l \le i+r$ for some $x_i\in X$.
\end{lemma}
\begin{proof}
    Assume the hypothesis. By Lemma \ref{cycle}, $G(n,r)$ contains a directed cycle of length 3. Let $D$ be a directed cycle of length 3 in $G(n,r)$. Since $X\cup Y$, $Y\cup Z$, and $Z\cup X$ are transitive, $D$ must contain a vertex each from $X$, $Y$, and $Z$. We first show that $G(n,r)$ can not contain a directed cycle of the form $z_l\rar y_j\rar x_i\rar z_l$. If $z_l\rar y_j\rar x_i$, then $j-r > l$ and $i-r > j$, so $l+r< j$ and $l+2r < j+r < i$. This implies $l < i-r$ and so $z_l\rar x_i$. Thus a directed cycle of the form $z_l\rar y_j\rar x_i\rar z_l$ does not exist in $G(n,r)$. Thus there is a directed cycle of the form $x_i\rar y_j\rar z_l\rar x_i$, where $i-r\le j$, $j-r\le l$, and $l-r\le i$. We get $i-r \le j\le i+2r$ and $i-2r\le l \le i+r$.
\end{proof}

\textbf{Remark 1}: In order to prove that sliding a token in $G(n,r)$ from a vertex $u$ to a vertex $x_i$, is a valid TS step from one acyclic set to another, we need to show that there is no directed cycle containing $x_i$ with tokens on every vertex of the cycle. Thus, by Lemma \ref{cycle1}, it is sufficient to prove that there are no tokens on vertices $y_j$ where $i-r \le j\le i+2r$ or there are no tokens on vertices $z_l$ where $i-2r\le l \le i+r$. Similarly, if we slide a token from a vertex $u$ to a vertex $y_j$, it is sufficient to prove that there are no tokens on vertices $x_i$ where $j-2r \le i\le j+r$ or there are no tokens on vertices $z_l$ where $j-r\le l \le j+2r$. Similarly, if we slide a token from a vertex $u$ to a vertex $z_l$, it is sufficient to prove that there are no tokens on vertices $x_i$ where $l-r\le i \le l+2r$ or there are no tokens on vertices $y_j$ where $l-2r \le j \le l+r$.\\

\noindent
\textbf{\textit{Observation 1}}: Let $A$ be an acyclic set of a tournament $G(n,r)$ for some $n\geq 0$ and $1\le r < n$. Place tokens on every vertex of $A$. Let $i$ be the largest subscript with a token on $x_i$. Then we can slide the tokens on vertices $z_{i+r+1}$, $z_{i+r+2}$,$\dots$, $z_n$ one by one from left to right to vertices $x_{i+1}$, $x_{i+2}$,$\dots$, $x_{n-r}$, respectively. We claim that these are a valid set of TS steps but we will prove it only for sliding token from $z_{i+r+1}$ to $x_{i+1}$ and the rest follows from symmetry. If sliding the token from $z_{i+r+1}$ to $x_{i+1}$ creates a directed cycle $x_{i+1}\rar y_p\rar z_q \rar x_{i+1}$ with a token on every vertex, then we see that $q\le i+r$ and $i+1-r\le p\le n$. Then $x_{i}\rar y_p\rar z_q \rar x_{i}$ is a directed cycle with a token on every vertex in $A$, a contradiction.\\
\\
\noindent
\textbf{\textit{Observation 2}}: Let $A$ be an acyclic set of a tournament $G(n,r)$ for some $n\geq 0$ and $1\le r < n$. Place tokens on every vertex of $A$. Let $j$ be the largest subscript with a token on $y_j$. Then we can slide the tokens on vertices $x_{j+r+1}$, $x_{j+r+2}$,$\dots$, $x_n$ one by one from left to right to vertices $y_{j+1}$, $y_{j+2}$,$\dots$, $y_{n-r}$, respectively. The proof is similar to the proof of \textit{Observation 1}.\\
\\
\noindent
\textbf{\textit{Observation 3}}: Let $A$ be an acyclic set of a tournament $G(n,r)$ for some $n\geq 0$ and $1\le r < n$. Place tokens on every vertex of $A$. Let $k$ be the largest subscript with a token on $z_k$. Then we can slide the tokens on vertices $y_{k+r+1}$, $y_{k+r+2}$,$\dots$, $y_n$ one by one from left to right to vertices $z_{k+1}$, $z_{k+2}$,$\dots$, $z_{n-r}$, respectively. The proof is similar to the proof of \textit{Observation 1}.

\begin{lemma}\label{lem:A-to-atmost2}
    Let $G(n,r)$ be a tournament for some $n\geq 2$ and $1\le r < n$. Given any acyclic set $A$ of $G(n,r)$ with vertices in all three sets $X$, $Y$, and $Z$, there exists a path under TS from $A$ to some acyclic set $B$, where $B$ has vertices in at most two of the sets $X$, $Y$, and $Z$.
\end{lemma}

\begin{proof}
    Assume the hypothesis. Place tokens on every vertex of $A$. Let $m$ be the largest subscript of a vertex in $A$. Without loss of generality, let $x_m\in A$. Slide the token on $x_m$ to $x_n$. If sliding the token on $x_m$ to $x_n$ creates a directed cycle $x_n\rar y_p\rar z_q\rar x_n$ with a token on every vertex, then since $q\le m$ and $m\le n$, $x_m\rar y_p\rar z_q\rar x_m$ is a directed cycle in $A$, a contradiction. Thus sliding the token on $x_m$ to $x_n$ is a valid TS step.

    Let $i\in \{n, n-1,\dots,2r+1\}$. For each $i$, starting with $i = n$, then $i = n-1$, and so on until $i = 2r+1$ or until we prove the result, we show that

    \begin{equation}\label{eq1}
    \begin{split}
        \text{we can slide the tokens in }A \text{ to end up with no tokens on vertices } y_{i-r} \text{ to } y_n \\
        \text{ or no tokens on vertices } z_{i-2r} \text{ to } z_n.
    \end{split}
    \end{equation}

    \noindent
    \textbf{\textit{Case 1}}: Let $i$ = $n$. If there are no tokens on any vertex from $y_{n-r}$ to $y_n$ or if there are no tokens on any vertex from $z_{n-2r}$ to $z_n$, then (\ref{eq1}) holds for $i = n$. Otherwise, choose the smallest $j\in \{n-r, n-r+1,\dots,n\}$ with a token on $y_j$ and choose the largest $l \in \{n-2r,n-2r+1,\dots,n\}$ with a token on $z_l$.

    If $l\ge j-r$, then $x_n\rar y_j\rar z_l\rar x_n$ is a directed cycle with a token on every vertex in $A$, a contradiction. So $l< j-r$. By Observation 3, we can slide the tokens on vertices $y_{l+r+1}$, $y_{l+r+2}$, $\dots,y_j, y_{j+1},\dots, y_n$, one at a time from left to right, to vertices $z_{l+1}$, $z_{l+2}$, $\dots,z_{j-r}, z_{j-r+1},$ $\dots, z_{n-r}$, respectively. There are no tokens left on vertices $y_{n-r}$ to $y_n$, so (\ref{eq1}) holds for $i = n$.

    \medskip
    \noindent
    
    \textbf{\textit{Case 2}}: Let $i < n$. We assume that either there are no tokens on vertices $y_{i-r+1}$ to $y_n$ or there are no tokens on vertices $z_{i-2r+1}$ to $z_n$.\\
    \noindent
    \textbf{\textit{Case 2(a)}}: Assume that there are no tokens on vertices $z_{i-2r+1}$ to $z_n$.\\
    If there is no token on $z_{i-2r}$, then (\ref{eq1}) holds for $i$. So assume that there is a token on $z_{i-2r}$. If there is no token on $x_i$, then slide the token on $z_{i-2r}$ to $x_i$. This a valid TS step since there are no tokens left on vertices $z_{i-2r}$ to $z_n$. So assume that there is a token on $x_i$. Then $y_{i-r}$ does not have a token, for otherwise $x_i\rar y_{i-r}\rar z_{i-2r}\rar x_i$ is a directed cycle with a token on every vertex, a contradiction. By Observation 3, we can slide the tokens on vertices $y_{i-r+1}$, $y_{i-r+2}$,\dots, $y_n$, one by one from left to right, to vertices $z_{i-2r+1}$, $z_{i-2r+2}$,\dots,$z_{n-r}$, respectively. There are no tokens left on vertices $y_{i-r}$ to $y_n$, so (\ref{eq1}) holds for $i$.

    \medskip
    \noindent
    \textbf{\textit{Case 2(b)}}: Assume that there are no tokens on vertices $y_{i-r+1}$ to $y_n$.\\
    If there is no token on $y_{i-r}$ or if there is no token on any vertex $z_p$ where $p\ge i-2r$, then (\ref{eq1}) holds for $i$. So assume that there is a token on $y_{i-r}$, and choose the smallest $l\in \{i-2r, i-2r+1,\dots,n\}$ with a token on $z_l$.

    Suppose $l> i+r$. Slide the token on $y_{i-r}$ to $z_{i+r}$. This is a valid TS step since there are no tokens left on vertices $y_{i-r}$ to $y_n$ and (\ref{eq1}) holds for $i$.

    Suppose $l\le i+r$. By Observation 2, we can slide the tokens on vertices $x_{i+1}$, $x_{i+2}\dots,x_n$ one by one from left to right to vertices $y_{i-r+1}$, $y_{i-r+2}\dots,y_{n-r}$, respectively. If there are no tokens left on any vertex in $X$, then we have reached an acyclic set with no vertex in $X$ and we are done. If not, then let $p\le i$ be the largest subscript with a token on $x_p$. If $p \ge l-r$, then $x_p\rar y_{i-r}\rar z_l\rar x_p$ is a directed cycle with a token on every vertex, a contradiction. Thus $p < l-r \le i$. By Observation 1, we can slide the tokens on vertices $z_{p+r+1}$, $z_{p+r+2}$, $\dots,z_n$ one by one from left to right to vertices $x_{p+1}$, $x_{p+2}, \dots,x_{n-r}$, respectively. Since $p+r+1\le l$, there are no tokens left on vertices $z_{i-2r}$, $z_{i-2r+1}$, $\dots,z_n$, so (\ref{eq1}) holds for $i$. This completes Case 2.\\

    We repeat this until we reach $i$ = $2r+1$. We see that either there are no tokens on vertices $y_{r+1}$ to $y_n$ or there are no tokens on vertices $z_1$ to $z_n$. If the latter is true, then we are done. So assume that there are no tokens on vertices $y_{r+1}$ to $y_n$ and there is a token on some vertex in $Z$. Let $\ell$ be the smallest subscript with a token on $z_l$. Choose largest $j \in \{1,2,\ldots, r\}$ with a token on $y_j$.

    If $j < l-2r$, then slide the tokens on vertices $y_j$, $y_{j-1}$, $\dots,y_1$ one by one in this order to vertices $z_{j+2r}$, $z_{j+2r-1}$, $\dots,z_{2r}$, respectively. These are a valid set of TS steps but we only prove that sliding the token on $y_j$ to $z_{j+2r}$ is a valid TS step and the rest follow from symmetry. When we slide the token on $y_j$ to $z_{j+2r}$ there are no tokens left on vertices $y_j$, $y_{j+1}$, $\dots,y_n$ and thus it is a valid TS move.

    If $j \geq l-2r$, then since for all $p$, $l-r\le p \le j+r$, we have that $x_p\rar y_j\rar z_l\rar x_p$ is a directed cycle in $G(n,r)$, and so there must be no token on vertices $x_{l-r}$, $x_{l-r+1}$, $\dots,x_{j+r}$. By Observation 2, we can slide the tokens on vertices $x_{j+r+1}$, $x_{j+r+2}$, $\dots,x_n$ one by one from left to right to vertices $y_{j+1}$, $y_{j+2}$, $\dots,y_{n-r}$, respectively. If there are no tokens on vertices $x_1$, $x_2$, $\dots,x_{l-r-1}$, then there is no token on any vertex in $X$ and we are done. So assume there is a token on $x_i$ for some $i\leq l-r-1$ such that $i$ is the largest subscript with a token on $x_i$. By Observation 1, we can slide the tokens on vertices $z_{i+r+1}$, $z_{i+r+2}$, $\dots,z_n$ one by one from left to right to vertices $x_{i+1}$, $x_{i+2}$, $\dots,x_{n-r}$. Now there is no token on any vertex in $Z$ and we are done.
\end{proof}

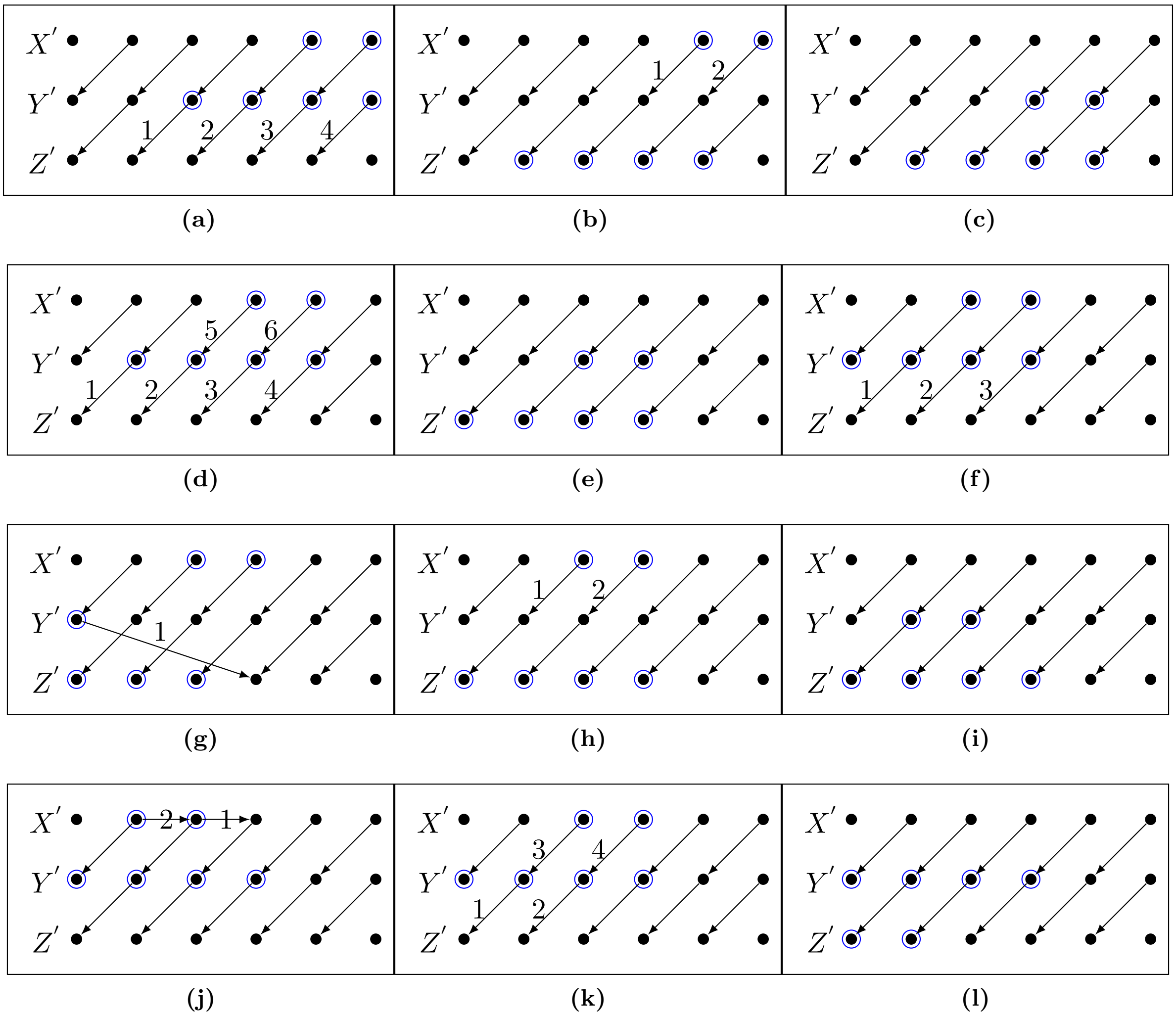
\begin{figure}
    \centering  
    \subfloat[]{\begin{tikzpicture}[framed,scale=0.8]
\tikzstyle{vertex} = [fill=black, circle, inner sep = 0pt, outer sep =0pt, minimum size = 1.5mm]

    \foreach \i in {1,2,3,4,5,6}
{
    \foreach \j in {1,2,3}
\node (x\i\j) [vertex] at (\i,\j) {};
}
\node at (0.5,1) (blabel) {$Z^{'}$};
\node at (0.5,2) (blabel) {$Y^{'}$};
\node at (0.5,3) (blabel) {$X^{'}$};

\path[draw=blue] (x63) circle[radius=0.15];\path[draw=blue] (x53) circle[radius=0.15];\path[draw=blue] (x32) circle[radius=0.15];\path[draw=blue] (x42) circle[radius=0.15];\path[draw=blue] (x52) circle[radius=0.15]; \path[draw=blue] (x62) circle[radius=0.15];

\node at (2.25,1.5) (blabel) {1};\node at (3.25,1.5) (blabel) {2};\node at (4.25,1.5) (blabel) {3};\node at (5.25,1.5) (blabel) {4};
\draw[edge] (x23) to (x12);\draw[edge] (x33) to (x22);\draw[edge] (x43) to (x32);\draw[edge] (x53) to (x42);
\draw[edge] (x22) to (x11);\draw[edge] (x32) to (x21);\draw[edge] (x42) to (x31);\draw[edge] (x52) to (x41); \draw[edge] (x63) to (x52); \draw[edge] (x62) to (x51);
\end{tikzpicture}}
\subfloat[]{\begin{tikzpicture}[framed,scale=0.8]

    \foreach \i in {1,2,3,4,5,6}
{
    \foreach \j in {1,2,3}
\node (x\i\j) [vertex] at (\i,\j) {};
}

\node at (0.5,1) (blabel) {$Z^{'}$};
\node at (0.5,2) (blabel) {$Y^{'}$};
\node at (0.5,3) (blabel) {$X^{'}$};

\path[draw=blue] (x63) circle[radius=0.15];\path[draw=blue] (x53) circle[radius=0.15];\path[draw=blue] (x21) circle[radius=0.15];\path[draw=blue] (x31) circle[radius=0.15];\path[draw=blue] (x41) circle[radius=0.15];\path[draw=blue] (x51) circle[radius=0.15];

\node at (4.25,2.5) (blabel) {1};\node at (5.25,2.5) (blabel) {2};
\draw[edge] (x23) to (x12);\draw[edge] (x33) to (x22);\draw[edge] (x43) to (x32);\draw[edge] (x53) to (x42);
\draw[edge] (x22) to (x11);\draw[edge] (x32) to (x21);\draw[edge] (x42) to (x31);\draw[edge] (x52) to (x41); \draw[edge] (x63) to (x52); \draw[edge] (x62) to (x51);
\end{tikzpicture}}
\subfloat[]{\begin{tikzpicture}[framed,scale=0.8]

    \foreach \i in {1,2,3,4,5,6}
{
    \foreach \j in {1,2,3}
\node (x\i\j) [vertex] at (\i,\j) {};
}

\node at (0.5,1) (blabel) {$Z^{'}$};
\node at (0.5,2) (blabel) {$Y^{'}$};
\node at (0.5,3) (blabel) {$X^{'}$};

\path[draw=blue] (x42) circle[radius=0.15];\path[draw=blue] (x52) circle[radius=0.15];\path[draw=blue] (x21) circle[radius=0.15];\path[draw=blue] (x31) circle[radius=0.15];\path[draw=blue] (x41) circle[radius=0.15];\path[draw=blue] (x51) circle[radius=0.15];

\draw[edge] (x23) to (x12);\draw[edge] (x33) to (x22);\draw[edge] (x43) to (x32);\draw[edge] (x53) to (x42);
\draw[edge] (x22) to (x11);\draw[edge] (x32) to (x21);\draw[edge] (x42) to (x31);\draw[edge] (x52) to (x41); \draw[edge] (x63) to (x52); \draw[edge] (x62) to (x51);
\end{tikzpicture}}
\hspace{0.8mm}
\subfloat[]{\begin{tikzpicture}[framed,scale=0.8]

    \foreach \i in {1,2,3,4,5,6}
{
    \foreach \j in {1,2,3}
\node (x\i\j) [vertex] at (\i,\j) {};
}

\node at (0.5,1) (blabel) {$Z^{'}$};
\node at (0.5,2) (blabel) {$Y^{'}$};
\node at (0.5,3) (blabel) {$X^{'}$};

\path[draw=blue] (x43) circle[radius=0.15];\path[draw=blue] (x53) circle[radius=0.15];\path[draw=blue] (x22) circle[radius=0.15];\path[draw=blue] (x32) circle[radius=0.15];\path[draw=blue] (x42) circle[radius=0.15];\path[draw=blue] (x52) circle[radius=0.15];

\node at (1.25,1.5) (blabel) {1};\node at (2.25,1.5) (blabel) {2};\node at (3.25,1.5) (blabel) {3};\node at (4.25,1.5) (blabel) {4}; \node at (3.25,2.5) (blabel) {5};\node at (4.25,2.5) (blabel) {6};
\draw[edge] (x23) to (x12);\draw[edge] (x33) to (x22);\draw[edge] (x43) to (x32);\draw[edge] (x53) to (x42);
\draw[edge] (x22) to (x11);\draw[edge] (x32) to (x21);\draw[edge] (x42) to (x31);\draw[edge] (x52) to (x41); \draw[edge] (x63) to (x52); \draw[edge] (x62) to (x51);
\end{tikzpicture}}
\subfloat[]{\begin{tikzpicture}[framed,scale=0.8]

    \foreach \i in {1,2,3,4,5,6}
{
    \foreach \j in {1,2,3}
\node (x\i\j) [vertex] at (\i,\j) {};
}

\node at (0.5,1) (blabel) {$Z^{'}$};
\node at (0.5,2) (blabel) {$Y^{'}$};
\node at (0.5,3) (blabel) {$X^{'}$};

\path[draw=blue] (x32) circle[radius=0.15];\path[draw=blue] (x42) circle[radius=0.15];\path[draw=blue] (x21) circle[radius=0.15];\path[draw=blue] (x31) circle[radius=0.15];\path[draw=blue] (x41) circle[radius=0.15];\path[draw=blue] (x11) circle[radius=0.15];

\draw[edge] (x23) to (x12);\draw[edge] (x33) to (x22);\draw[edge] (x43) to (x32);\draw[edge] (x53) to (x42);
\draw[edge] (x22) to (x11);\draw[edge] (x32) to (x21);\draw[edge] (x42) to (x31);\draw[edge] (x52) to (x41); \draw[edge] (x63) to (x52); \draw[edge] (x62) to (x51);
\end{tikzpicture}} 
\subfloat[]{\begin{tikzpicture}[framed,scale=0.8]

    \foreach \i in {1,2,3,4,5,6}
{
    \foreach \j in {1,2,3}
\node (x\i\j) [vertex] at (\i,\j) {};
}

\node at (0.5,1) (blabel) {$Z^{'}$};
\node at (0.5,2) (blabel) {$Y^{'}$};
\node at (0.5,3) (blabel) {$X^{'}$};

\path[draw=blue] (x33) circle[radius=0.15];\path[draw=blue] (x43) circle[radius=0.15];\path[draw=blue] (x12) circle[radius=0.15];\path[draw=blue] (x22) circle[radius=0.15];\path[draw=blue] (x32) circle[radius=0.15];\path[draw=blue] (x42) circle[radius=0.15];

\node at (1.25,1.5) (blabel) {1};\node at (2.25,1.5) (blabel) {2};\node at (3.25,1.5) (blabel) {3};
\draw[edge] (x23) to (x12);\draw[edge] (x33) to (x22);\draw[edge] (x43) to (x32);\draw[edge] (x53) to (x42);
\draw[edge] (x22) to (x11);\draw[edge] (x32) to (x21);\draw[edge] (x42) to (x31);\draw[edge] (x52) to (x41); \draw[edge] (x63) to (x52); \draw[edge] (x62) to (x51);
\end{tikzpicture}} 
\hspace{0.8mm}
\subfloat[]{\begin{tikzpicture}[framed,scale=0.8]

    \foreach \i in {1,2,3,4,5,6}
{
    \foreach \j in {1,2,3}
\node (x\i\j) [vertex] at (\i,\j) {};
}

\node at (0.5,1) (blabel) {$Z^{'}$};
\node at (0.5,2) (blabel) {$Y^{'}$};
\node at (0.5,3) (blabel) {$X^{'}$};

\path[draw=blue] (x33) circle[radius=0.15];\path[draw=blue] (x43) circle[radius=0.15];\path[draw=blue] (x12) circle[radius=0.15];\path[draw=blue] (x11) circle[radius=0.15];\path[draw=blue] (x21) circle[radius=0.15];\path[draw=blue] (x31) circle[radius=0.15];

\node at (2.4,1.8) (blabel) {1};
\draw[edge] (x23) to (x12);\draw[edge] (x33) to (x22);\draw[edge] (x43) to (x32);\draw[edge] (x53) to (x42);
\draw[edge] (x22) to (x11);\draw[edge] (x32) to (x21);\draw[edge] (x42) to (x31);\draw[edge] (x52) to (x41); \draw[edge] (x63) to (x52); \draw[edge] (x62) to (x51); \draw[edge] (x12) to (x41);
\end{tikzpicture}} 
\subfloat[]{\begin{tikzpicture}[framed,scale=0.8]

    \foreach \i in {1,2,3,4,5,6}
{
    \foreach \j in {1,2,3}
\node (x\i\j) [vertex] at (\i,\j) {};
}

\node at (0.5,1) (blabel) {$Z^{'}$};
\node at (0.5,2) (blabel) {$Y^{'}$};
\node at (0.5,3) (blabel) {$X^{'}$};

\path[draw=blue] (x33) circle[radius=0.15];\path[draw=blue] (x43) circle[radius=0.15];\path[draw=blue] (x41) circle[radius=0.15];\path[draw=blue] (x11) circle[radius=0.15];\path[draw=blue] (x21) circle[radius=0.15];\path[draw=blue] (x31) circle[radius=0.15];

\node at (2.25,2.5) (blabel) {1};\node at (3.25,2.5) (blabel) {2};
\draw[edge] (x23) to (x12);\draw[edge] (x33) to (x22);\draw[edge] (x43) to (x32);\draw[edge] (x53) to (x42);
\draw[edge] (x22) to (x11);\draw[edge] (x32) to (x21);\draw[edge] (x42) to (x31);\draw[edge] (x52) to (x41); \draw[edge] (x63) to (x52); \draw[edge] (x62) to (x51);
\end{tikzpicture}} 
\subfloat[]{\begin{tikzpicture}[framed,scale=0.8]

    \foreach \i in {1,2,3,4,5,6}
{
    \foreach \j in {1,2,3}
\node (x\i\j) [vertex] at (\i,\j) {};
}

\node at (0.5,1) (blabel) {$Z^{'}$};
\node at (0.5,2) (blabel) {$Y^{'}$};
\node at (0.5,3) (blabel) {$X^{'}$};

\path[draw=blue] (x22) circle[radius=0.15];\path[draw=blue] (x32) circle[radius=0.15];\path[draw=blue] (x41) circle[radius=0.15];\path[draw=blue] (x11) circle[radius=0.15];\path[draw=blue] (x21) circle[radius=0.15];\path[draw=blue] (x31) circle[radius=0.15];

\draw[edge] (x23) to (x12);\draw[edge] (x33) to (x22);\draw[edge] (x43) to (x32);\draw[edge] (x53) to (x42);
\draw[edge] (x22) to (x11);\draw[edge] (x32) to (x21);\draw[edge] (x42) to (x31);\draw[edge] (x52) to (x41); \draw[edge] (x63) to (x52); \draw[edge] (x62) to (x51);
\end{tikzpicture}}
\hspace{0.8mm}
\subfloat[]{\begin{tikzpicture}[framed,scale=0.8]

    \foreach \i in {1,2,3,4,5,6}
{
    \foreach \j in {1,2,3}
\node (x\i\j) [vertex] at (\i,\j) {};
}

\node at (0.5,1) (blabel) {$Z^{'}$};
\node at (0.5,2) (blabel) {$Y^{'}$};
\node at (0.5,3) (blabel) {$X^{'}$};

\path[draw=blue] (x23) circle[radius=0.15];\path[draw=blue] (x33) circle[radius=0.15];\path[draw=blue] (x42) circle[radius=0.15];\path[draw=blue] (x12) circle[radius=0.15];\path[draw=blue] (x22) circle[radius=0.15];\path[draw=blue] (x32) circle[radius=0.15];

\node at (2.5,3) (blabel) {2};\node at (3.5,3) (blabel) {1};
\draw[edge] (x23) to (x12);\draw[edge] (x33) to (x22);\draw[edge] (x43) to (x32);\draw[edge] (x53) to (x42);
\draw[edge] (x22) to (x11);\draw[edge] (x32) to (x21);\draw[edge] (x42) to (x31);\draw[edge] (x52) to (x41); \draw[edge] (x63) to (x52); \draw[edge] (x62) to (x51);  \draw[edge] (x23) to (x33);  \draw[edge] (x33) to (x43);
\end{tikzpicture}}
\subfloat[]{\begin{tikzpicture}[framed,scale=0.8]

    \foreach \i in {1,2,3,4,5,6}
{
    \foreach \j in {1,2,3}
\node (x\i\j) [vertex] at (\i,\j) {};
}

\node at (0.5,1) (blabel) {$Z^{'}$};
\node at (0.5,2) (blabel) {$Y^{'}$};
\node at (0.5,3) (blabel) {$X^{'}$};

\path[draw=blue] (x43) circle[radius=0.15];\path[draw=blue] (x33) circle[radius=0.15];\path[draw=blue] (x42) circle[radius=0.15];\path[draw=blue] (x12) circle[radius=0.15];\path[draw=blue] (x22) circle[radius=0.15];\path[draw=blue] (x32) circle[radius=0.15];

\node at (1.25,1.5) (blabel) {1};\node at (2.25,1.5) (blabel) {2};\node at (2.25,2.5) (blabel) {3};\node at (3.25,2.5) (blabel) {4};
\draw[edge] (x23) to (x12);\draw[edge] (x33) to (x22);\draw[edge] (x43) to (x32);\draw[edge] (x53) to (x42);
\draw[edge] (x22) to (x11);\draw[edge] (x32) to (x21);\draw[edge] (x42) to (x31);\draw[edge] (x52) to (x41); \draw[edge] (x63) to (x52); \draw[edge] (x62) to (x51);
\end{tikzpicture}}
\subfloat[]{\begin{tikzpicture}[framed,scale=0.8]

    \foreach \i in {1,2,3,4,5,6}
{
    \foreach \j in {1,2,3}
\node (x\i\j) [vertex] at (\i,\j) {};
}

\node at (0.5,1) (blabel) {$Z^{'}$};
\node at (0.5,2) (blabel) {$Y^{'}$};
\node at (0.5,3) (blabel) {$X^{'}$};

\path[draw=blue] (x11) circle[radius=0.15];\path[draw=blue] (x21) circle[radius=0.15];\path[draw=blue] (x42) circle[radius=0.15];\path[draw=blue] (x12) circle[radius=0.15];\path[draw=blue] (x22) circle[radius=0.15];\path[draw=blue] (x32) circle[radius=0.15];

\draw[edge] (x23) to (x12);\draw[edge] (x33) to (x22);\draw[edge] (x43) to (x32);\draw[edge] (x53) to (x42);
\draw[edge] (x22) to (x11);\draw[edge] (x32) to (x21);\draw[edge] (x42) to (x31);\draw[edge] (x52) to (x41); \draw[edge] (x63) to (x52); \draw[edge] (x62) to (x51);
\end{tikzpicture}}
    \caption{Illustrating Lemma \ref{lem:right-left-2} on the tournament $G(6,1)$ starting from the right acyclic set of $X\cup Y$ of size 6. We have only drawn those edges that are used for token sliding for better visualization. The label on the edges denote the order of the token sliding steps performed to obtain the next step.}
    \label{fig:visual}
\end{figure}

\begin{algorithm}\caption{}\label{alg2}
\begin{algorithmic}
\State $X^{'} \gets X$
\State $Y^{'} \gets Y$
\State $Z^{'} \gets Z$
\State $i \gets $ the smallest subscript such that $x_{i}^{'} \in X^{'}$ has a token if it exists or $j+r$ where $j$ is the smallest subscript such that $y_{j}^{'} \in Y^{'}$ has a token
\While{$i \neq 2r+1$}
    \If{$i > 2r+1$}
        \State In increasing order of the indices, slide every token in $Y^{'}$ one at a time from $y_l^{'}$ to $z_{l-r}^{'}$
        \State In increasing order of the indices, slide every token in $X^{'}$ one at a time from $x_p^{'}$ to $y_{p-r}^{'}$
        \State  $X_{0} \gets X^{'}$, $X^{'}\gets Y^{'}$, $Y^{'}\gets Z^{'}$, and $Z^{'}\gets X_{0}$
        \State $i \gets i-r$
    \Else
        \State In decreasing order of the indices, slide every token in $Y^{'}$ one at a time to $y_{r}^{'}$, $y_{r+1}^{'}$, $\dots$
        \State In decreasing order of the indices, slide every token on $X^{'}$ one at a time to $x_{2r+1}^{'}$, $x_{2r+2}^{'}$, $\dots$
        \State $i \gets 2r+1$
    \EndIf
\EndWhile
\end{algorithmic}
\end{algorithm}

Note that, in Algorithm \ref{alg2}, when there is no $x_{i}^{'} \in X^{'}$ that has a token the index $i$ acts as a bookmark and we ignore all the steps corresponding to vertices of $X^{'}$ since there are no tokens on vertices of $X^{'}$.

\begin{lemma}\label{lem:right-left-1}
    Let $G(n,r)$ be a tournament for some $n\geq 2$ and $1\le r < n$. Suppose $r \ge n/2$ and $k \le r+1$. Let $A$ be the rightmost acyclic set of $X\cup Y$ of size $k$. Then there exists a path under TS from $A$ to $B$, where $B$ is the leftmost acyclic set of $X\cup Y$, or $Y\cup Z$, or $Z\cup X$ of size $k$.
\end{lemma}
\begin{proof}
    Assume the hypotheses. Since $k\le r+1$, the rightmost acyclic set of $X\cup Y$ of size $k$ is $\{y_j, y_{j+1},\dots, y_n\}$, for some $j\ge n-r$. Place a token on each vertex $y_j$ through $y_n$. If $j> r+1$, slide the tokens on vertices $y_j$, $y_{j+1}$,$\dots, y_n$, one at a time from left to right, to vertices $z_{j-r}$, $z_{j-r+1}$,$\ldots, z_{n-r}$, respectively. Since $r\ge n/2$, we have $j-r \le r+1$. Thus we can slide the tokens on vertices $z_{j-r}$, $z_{j-r+1}$,$\ldots, z_{n-r}$, one at a time from left to right, to vertices $x_1$, $x_2$, $\ldots$, $x_{k}$, respectively, which is the leftmost acyclic set of $X\cup Y$ of size $k$.

    If $j\le r+1$, then slide the tokens on vertices $y_j$, $y_{j+1}$,$\dots, y_n$, one at a time from left to right, to vertices $z_{1}$, $z_{2}$,$\ldots, z_{k}$, respectively, which is the leftmost acyclic set of $Z\cup X$ of size $k$.
\end{proof}

\begin{lemma}\label{lem:right-left-2}
    Let $G(n,r)$ be a tournament for some $n\geq 2$ and $1\le r < n$. Suppose $r < n/2$ and $k \le 2n-3r+1$. Let $A$ be the rightmost acyclic set of $X\cup Y$ of size $k$. Then there exists a path under TS from $A$ to $B$, where $B$ is the leftmost acyclic set of $X\cup Y$, or $Y\cup Z$, or $Z\cup X$ of size $k$.
\end{lemma}
\begin{proof}
    Assume the hypotheses. Place tokens on every vertex of $A$. The rightmost acyclic set of $X\cup Y$ of size $k$ is of the form $\{x_i$, $y_{i-r}$, $x_{i+1}$, $\dots,x_{n}$, $y_{n-r}$, $y_{n-r+1},\dots,y_n\}$ or of the form $\{y_{i-r-1}$, $x_{i}$, $y_{i-r}$, $x_{i+1},\dots$, $x_{n}$, $y_{n-r}$, $y_{n-r+1}$, $\dots,y_n\}$, for some $2r+1\le i\le n$. (The rightmost acyclic set of $X\cup Y$ of size $2n-3r+1$ is $\{y_{r}$, $x_{2r+1}$, $y_{r+1}$, $x_{2r+2},\dots$, $x_{n}$, $y_{n-r}$, $y_{n-r+1}$, $\dots,y_n\}$.) We describe a set of valid TS steps for the second form. For the first form, just ignore the steps corresponding to the token initially placed on the vertex $y_{i-r-1}$.

    Apply Algorithm \ref{alg2}. We prove that each step in Algorithm \ref{alg2} is a valid TS step. At each step in Algorithm \ref{alg2}, we see that the tokens in $X^{'}$ are on the vertices $x_{i}^{'}$, $x_{i+1}^{'}$,\dots, the tokens in $Y^{'}$ are on the vertices $y_{i-r-1}^{'}$, $y_{i-r}^{'}$,\dots, and there are no tokens on any vertex of $Z^{'}$. Algorithm \ref{alg2}  slides the tokens along the left diagonal, i.e., along $x_{j}\rar y_{j-r} \rar z_{j-2r}$ while $j > 2r+1$ and then if $j < 2r+1$, it slides the tokens to the right to vertices $x_{2r+1}$, $x_{2r+2},\dots$.

    While $i > 2r+1$, we prove that sliding the token on $y_{i-r-1}^{'}$ to $z_{i-2r-1}^{'}$ and then sliding the token on $x_{i}^{'}$ to $y_{i-r}^{'}$ does not create a directed cycle with a token on every vertex. When we slide the token from $y_{l}^{'}$ to $z_{l-r}^{'}$, there are no tokens on vertices $y_1^{'}$, $y_2^{'}$, $\dots,y_{l}^{'}$, therefore we will not create a directed cycle of the form $x_p^{'}\rar y_q^{'}\rar z_{l-r}^{'}\rar x_p^{'}$ with a token on every vertex (as this requires $q \leq l$). 
    Similarly, when we slide the token from $x_{p}^{'}$ to $y_{p-r}^{'}$, there are no tokens on vertices $x_1^{'}$, $x_2^{'}$,$\dots$, $x_{p}^{'}$, therefore we will not create a directed cycle of the form $x_t^{'}\rar y_{p-r}^{'}\rar z_{q}^{'}\rar x_t^{'}$ with a token on every vertex (as this requires $t \leq p$).

    While $i< 2r+1$, there are no tokens on any vertex of $Z^{'}$ and we only slide tokens on the vertices of $X^{'}\cup Y^{'}$. Since $X^{'}\cup Y^{'}$ is transitive, there are no directed cycles. Thus Algorithm \ref{alg2} executes valid TS steps.

    We will now drop the superscript ${'}$ for ease of writing. Once we execute Algorithm \ref{alg2}, we obtain an acyclic set with tokens on all its vertices $x_{2r+1}$ through $x_a$ and vertices $y_{r}$ through $y_a$, where $a \leq  n$. (We mark this acyclic set as \emph{configuration *} and refer to it later in the paper.) For each $r+1 \le j \le a$, one by one in the increasing order of the indices, slide the token on $y_{j}$ to $z_{j-r}$. Suppose we create a directed cycle of the form $x_p \rar y_q \rar z_{j-r}$ with tokens on every vertex, then $q \le j$ and thus $q = r$. Although $y_r$ has a token, there are no tokens on vertices $x_1$ through $x_{2r}$, thus we cannot created a directed cycle with token on every vertex. Thus these are a set of valid TS steps. Then slide the token on the vertex $y_{r}$ to $z_{a-r+1}$. Similarly, for each $2r+1\le l \le a$, one by one in the increasing order of the indices, slide the token on $x_{l}$ to $y_{l-r}$. We now have tokens on vertices $y_{r+1}$ through $y_{a-r}$, and on vertices $z_1$ through $z_{a-r+1}$.

    Now slide the tokens on vertices $y_{r+1}$ through $y_{a-r}$, one by one in decreasing order of indices, to vertices $y_{2r+1}$ through $y_{a}$. Since there are no tokens on vertices of $X$, these are a set of valid TS steps. Finally, slide the tokens on vertices $z_{r+1}$, $z_{r+2}$, $\ldots$, $z_{a-r}$, one by one from left to right, to vertices $x_{1}$, $x_2$, $\ldots$, $x_{a-2r}$, respectively, and then slide the tokens on vertices $y_{2r+1}$, $y_{2r+2}$, $\ldots$, $y_{a}$, one by one from left to right, to vertices $z_{r+1}$, $z_{r+2}$, $\ldots$, $z_{a-r}$, respectively, to reach the leftmost acyclic set of $Z\cup X$ of size $k$, i.e., $\{z_1$, $z_2$, $\dots$, $z_{r+1}$, $x_{1}$, $z_{r+2}$, $x_{2}$, $\dots$, $z_{a-r}$, $x_{a-2r}$, $z_{a-r+1}\}$. We see why these are a set of valid TS steps. Note that, when we slide the token on $z_{r+1}$ to vertex $x_1$, suppose we create a directed cycle of the form $x_1\rar y_{j'}\rar z_{l'}$, where $1\le j' \le 2r+1$ and $1\le l' \le r+1$ (by Lemma \ref{cycle1}). Since there are no tokens on vertices $y_1$ through $y_{2r}$, we have $j' = 2r+1$ which implies $l' = r+1$ (by the orientation of edges between $Y$ and $Z$). However, we slid the token on $z_{r+1}$ to $x_1$ and thus avoiding a directed cycle of the form $x_1\rar y_{j'}\rar z_{l'}$ with a token on every vertex.
\end{proof}

\begin{lemma}\label{lem:left-left-1}
    Let $G(n,r)$ be a tournament for some $n\geq 2$ and $1\le r < n$. Suppose $r \ge n/2$ and $k \le r+1$. There exists a sequence of token sliding steps from the leftmost acyclic set of $X\cup Y$ of size $k$ to the leftmost acyclic set of $Y\cup Z$ and to the leftmost acyclic set of $Z\cup X$ of size $k$.
\end{lemma}
\begin{proof}
    Assume the hypotheses. The leftmost acyclic set of $X\cup Y$ of size $k$ is of the form $\{x_1, x_2, \dots, x_{k}\}$; place tokens on every vertex. We can easily see that we can slide the tokens on vertices $x_1, x_2, \dots, x_{k}$, one by one from left to right, to vertices $y_1, y_2, \dots, y_{k}$, respectively, which is the leftmost acyclic set of $Y\cup Z$ of size $k$. Similarly, we can reach the leftmost acyclic set of $Z\cup X$ of size $k$ under TS.
\end{proof}

\begin{lemma}\label{lem:left-left-2}
    Let $G(n,r)$ be a tournament for some $n\geq 2$ and $1\le r < n$. Suppose $r < n/2$ and $k \le 2n-3r+1$. There exists a sequence of token sliding steps from the leftmost acyclic set of $X\cup Y$ of size $k$ to the leftmost acyclic set of $Y\cup Z$ and to the leftmost acyclic set of $Z\cup X$ of size $k$.
\end{lemma}
\begin{proof}

    Assume the hypotheses. The leftmost acyclic set of $X\cup Y$ of size $k$ is of the form $\{x_1$, $x_{2}$, \ldots, $x_{r+1}$, $y_{1}$, $x_{r+2}$, $y_2$, \dots, $x_i$, $y_{i-r}\}$ or of the form $\{x_1$, $x_{2}$, \ldots, $x_{r+1}$, $y_{1}$, $x_{r+2}$, $y_2$, \dots, $x_i$, $y_{i-r}$, $x_{i+1}\}$, where $i = (k + r -1) /2$. (The leftmost acyclic set of $X\cup Y$ of size $2n-3r+1$ is $\{x_1$, $x_{2}$, \ldots, $x_{r+1}$, $y_{1}$, $x_{r+2}$, $y_2$, \dots, $x_{n-r}$, $y_{n-2r}$, $x_{n-r+1}\}$.) We describe a set of valid TS steps only for the second form, and for the first form the proof is similar.

    Let $A$ be the leftmost acyclic set of $X\cup Y$ of size $k$ of the form $\{x_1$, $x_{2}$, \ldots, $x_{r+1}$, $y_{1}$, $x_{r+2}$, $y_2$, \dots, $x_i$, $y_{i-r}$, $x_{i+1}\}$, where $i = (k + r -1) /2$. Let $B$ be $\{y_r$, $x_{2r+1}$, $y_{r+1}$, $\ldots$, $x_{a}$, $y_{a-r}$, $y_{a-r+1}$, $\dots$, $y_{a}\}$, where $a$ = $(k+3r-1)/2$; $B$ is an acyclic set of $X\cup Y$ of size $k$. We can easily verify that there is a bijection $f: (A\setminus B) \rar (B\setminus A)$, such that whenever $f(u) = v$ we have $u \rar v$ in $G(n,r)$. Thus, under TS, we reach $B$ from $A$ by sliding token from $u$ to $v$ whenever $f(u)$ = $v$ for each $u\in A\setminus B$. Since the tokens remain in $X\cup Y$ these are a set of valid TS steps. Note that $B$ is the same acyclic set that was marked as configuration * in the penultimate paragraph of the proof of Lemma \ref{lem:right-left-2}. There we proved that, under TS, from $B$ we can reach the leftmost acyclic set of $Z\cup X$ of size $k$.

    By repeating all these steps one more time, starting from the leftmost acyclic set of $Z\cup X$ of size $k$, we can reach the leftmost acyclic set of $Y\cup Z$ of size $k$, under TS.
\end{proof}

\begin{theorem}
    Let $G(n,r)$ be a tournament for some $n\geq 2$ and $1\le r < n$. The reconfiguration graph of acyclic sets of $G(n,r)$ of size $k$ under TS is strongly connected if and only if one of the following conditions hold:
    \begin{itemize}[topsep = 0pt, noitemsep]
        \item $r < n/2$ and $k\le 2n-3r+1$, or
        \item $r\ge n/2$ and $k \le r+1$.
    \end{itemize}
\end{theorem}
\begin{proof}
    Let $G(n,r)$ be a tournament for some $n\geq 2$ and $1\le r < n$. Suppose $r < n/2$ and $k > 2n-3r+1$, or $r\ge n/2$ and $k > r+1$; then by Lemma \ref{lem:not-strongly-connected}, the reconfiguration graph of acyclic sets of $G(n,r)$ of size $k$ under TS is not strongly connected.

    Now assume that $r < n/2$ and $k\le 2n-3r+1$, or $r\ge n/2$ and $k \le r+1$. Let $A$ and $B$ be any two acyclic sets of $G(n,r)$ of size $k$. We shall prove that the reconfiguration graph of acyclic sets of $G(n,r)$ of size $k$ under TS is strongly connected. By Lemmas \ref{lem:left-left-1} and \ref{lem:left-left-2}, and symmetry of $G(n, r)$, between any two leftmost acyclic sets of size $k$ of $X \cup Y$, $Y\cup Z$, and $Z \cup X$, there is a bi-directional TS path in the reconfiguration graph. Thus it suffices to prove that given any acyclic set of $G(n,r)$ of size $k$, there is a TS path to the leftmost acyclic set of size $k$ of $X \cup Y$ or $Y\cup Z$ or $Z \cup X$, and vice versa.

    Let $A$ be any acyclic set of $G(n,r)$ of size $k$. By Lemma \ref{lem:A-to-atmost2}, there is a TS path from $A$ to an acyclic set, say $A_1$, which has vertices in at most two of the sets $X$, $Y$, and $Z$. Without loss of generality, let $A_1\subseteq X\cup Y$. Since $X\cup Y$ is transitive, there is a TS path from $A_1$ to the rightmost acyclic set of size $k$ of $X\cup Y$. By Lemmas \ref{lem:right-left-1} and \ref{lem:right-left-2}, there is a TS path from the rightmost acyclic set of $X\cup Y$ of size $k$ to the leftmost acyclic set of $X\cup Y$, or the leftmost acyclic set of $Y\cup Z$, or the leftmost acyclic set of $Z\cup X$ of size $k$.

    Let $G^{c}(n,r)$ be the complement of $G(n,r)$, that is, the tournament obtained from $G(n, r)$ by reversing all arcs. Partition the vertex-set of $G^{c}(n,r)$ into $X^{'}$, $Y^{'}$, and $Z^{'}$ as defined in Proposition \ref{prop:iso}. Since $G^{c}(n,r)$ is isomorphic to $G(n,r)$, it also satisfies all the results proved so far. Moreover, an acyclic set of $G(n,r)$ is also an acyclic set of $G^{c}(n,r)$. Furthermore, if we can slide a token along $x_i \rar y_j$ in $G(n, r)$, then we can slide the token along $y_j \rar x_i$ in $G^{c}(n,r)$. Thus, let us suppose again that $A$ is any acyclic set of $G(n, r)$. Since $G(n, r)$ is isomorphic to $G^c(n,r)$, it follows that $A$ is also an acyclic set in $G^c(n,r)$. As in the previous paragraph, let us find a TS sequence from $A$ to the rightmost (in $G^c(n, r)$) acyclic set, say $A'$, of size $k$ in $X \cup Y$. In $G(n, r)$, this yields a TS sequence from $A'$ (which is the \emph{leftmost} acyclic set of size $k$ in $X \cup Y$ with respect to $G(n, r)$ as the isomorphism reverses the orders of sets) to $A$. This completes the proof.     
\end{proof}

\section{Conclusion}

Here we proved that, for a tournament, deciding whether there exists a TAR reconfiguration sequence between two acyclic sets of size at least $\ell$ such that at each step we have at least $\ell$ tokens is PSPACE-complete. However, for a tournament, the complexity of deciding whether there exists a TS/TJ reconfiguration sequence between two acyclic sets of size $\ell$ is unknown. In Section \ref{sec:u5}, we found both necessary and sufficient condition for the reconfiguration graph of acyclic sets of $G(n,r)$ of size $k$ under TS to be strongly connected, but in general for $U_5$-free tournaments and for $D_4$-free tournaments a full characterization is still unknown.

\section*{Declaration}

Authors declare that they have not used any LLMs or generative AI in the preparation of this paper. There are no conflicts of interest known to the authors.

\end{document}